\documentclass[11pt]{article}

\usepackage[letterpaper,margin=1in]{geometry}
\usepackage{amsmath,amssymb,amsthm,mathtools}
\usepackage{microtype}
\usepackage{enumitem}
\usepackage{aliascnt}
\usepackage{authblk}
\usepackage{xcolor}
\definecolor{linkblue}{RGB}{24,63,112}
\usepackage{tikz}
\usetikzlibrary{arrows.meta,positioning}
\usepackage[colorlinks=true,allcolors=linkblue]{hyperref}
\usepackage[nameinlink,noabbrev,capitalise]{cleveref}

\newtheorem{theorem}{Theorem}[section]
\newaliascnt{proposition}{theorem}
\newtheorem{proposition}[proposition]{Proposition}
\aliascntresetthe{proposition}
\newaliascnt{lemma}{theorem}
\newtheorem{lemma}[lemma]{Lemma}
\aliascntresetthe{lemma}
\newaliascnt{corollary}{theorem}
\newtheorem{corollary}[corollary]{Corollary}
\aliascntresetthe{corollary}
\newaliascnt{definition}{theorem}

\aliascntresetthe{definition}
\theoremstyle{definition}
\newaliascnt{example}{theorem}
\newtheorem{example}[example]{Example}
\aliascntresetthe{example}
\theoremstyle{remark}
\newaliascnt{remark}{theorem}
\newtheorem{remark}[remark]{Remark}
\aliascntresetthe{remark}

\newcommand{\T}{\mathbb T}
\newcommand{\g}{\mathfrak g}
\newcommand{\Ad}{\operatorname{Ad}}
\newcommand{\ad}{\operatorname{ad}}
\newcommand{\Log}{\operatorname{Log}}
\newcommand{\dexp}{\operatorname{dexp}}
\newcommand{\tr}{\operatorname{tr}}
\newcommand{\dd}{\mathrm d}
\DeclarePairedDelimiter{\norm}{\lVert}{\rVert}
\DeclarePairedDelimiter{\abs}{\lvert}{\rvert}
\DeclarePairedDelimiterX{\ip}[2]{\langle}{\rangle}{#1,#2}
\newcommand{\R}{\mathbb R}
\newcommand{\eps}{\varepsilon}
\newcommand{\pa}{\partial}
\newcommand{\cR}{\mathcal R}

\numberwithin{equation}{section}
\AtBeginDocument{\setlength{\parfillskip}{0pt plus .7\textwidth}}

\title{Convergence and Richardson extrapolation\\of the Wilson flow in lattice Yang--Mills theory}
\author{Tsogtgerel Gantumur}
\affil{McGill University\\National University of Mongolia}
\date{December 2026}

\makeatletter
\newcommand{\lpar}{\mathpalette\lpar@\relax}
\newcommand{\lpar@}[2]{\raisebox{\depth}{\scalebox{1}[0.7]{$\m@th#1\parallel$}}}
\makeatother

\DeclareTextSymbolDefault{\textsection}{OMS}
\crefformat{subsection}{\S#2#1#3}
\crefmultiformat{subsection}{\S\S#2#1#3}{ and~#2#1#3}{, #2#1#3}{ and~#2#1#3}
\Crefformat{subsection}{Section~#2#1#3}
\Crefmultiformat{subsection}{Sections~#2#1#3}{ and~#2#1#3}{, #2#1#3}{ and~#2#1#3}
\begin{document}
\maketitle

\begin{abstract}
The Wilson flow is the gradient flow of Wilson's plaquette action for lattice gauge fields. We prove that it converges with second order to the Yang--Mills heat flow, for smooth solutions on the flat torus in dimensions $d\ge2$ and compact matrix structure groups. If the initial link variables are the parallel transports of the initial connection, the estimate holds in every fixed discrete Sobolev norm, and no gauge transformation is needed to compare the two solutions. The main difficulty is that, because of gauge invariance, the equation has no diffusion along the gauge orbits. We prove stability in two ways, by adding a gauge term that restores the missing diffusion, as in the DeTurck trick, and by estimating the original equation directly. The first argument also covers small perturbations of the initial data, down to the scale-critical Sobolev index $d/2-1$.

Furthermore, we show that the error has an expansion in even powers of the mesh size, with coefficients independent of the mesh. Richardson extrapolation from two meshes therefore cancels the leading term, and gives fourth-order accuracy. This is an alternative to the Zeuthen flow, which removes the leading error by modifying the flow equation. Extrapolation from $m$ meshes gives accuracy of order $2m$. The initial link variables need not be the exact parallel transports, and the values of the connection at the link midpoints are sufficient for every $m$.
\end{abstract}



\section{Introduction}
\label{sec:intro}

We study the Wilson discretization of the Yang--Mills heat flow
\begin{equation}
 \dot B=-\delta_BF_B
\end{equation}
for connections $B$ on the flat torus $\T^d$, $d\ge2$, where $F_B$ is the curvature and $\delta_B$ is the adjoint of the covariant exterior derivative. The discretization is called the Wilson flow, and was introduced by L\"uscher \cite{Luscher2010maps,Luscher2010}. It is the gradient flow of Wilson's plaquette action on the space of lattice connections. Let $h$ be the mesh size, and let $V$ denote the link variables, which are close to $e^{hB_i}$ on the links (edges) in direction $i$. Then $h^{-1}\dot VV^{-1}$ is the lattice counterpart of $\dot B$, and the Wilson flow reads
\begin{equation}
 h^{-1}\dot VV^{-1}=-J_h^W(V),
\end{equation}
where $J_h^W$ is the gradient of the action, and corresponds to $\delta_BF_B$. The flow is used to define gauge-invariant observables at positive flow time, and its formal continuum limit is the Yang--Mills heat flow. We prove this limit for smooth solutions, with the optimal order in the mesh size.

We work on the trivial principal $G$-bundle over $\T^d$, where $G$ is a compact matrix Lie group, and use a uniform periodic cubical lattice of mesh size $h$. The exact sample of a continuum connection $B$ is the lattice connection whose link variable from $x$ to $x+he_i$ is the parallel transport $U_B(x,x+he_i)$. We compare lattice connections through their normalized logarithms, that is, the matrix logarithms of the link variables divided by $h$. To measure lattice fields we use discrete Sobolev norms. Let $\Delta_h$ be the nonnegative lattice Laplacian and let $L_h^2$ denote the discrete $L^2$ space with volume weight $h^d$. We define
\begin{equation}
 \norm{u}_{H_h^r}=\norm{(I+\Delta_h)^{r/2}u}_{L_h^2},\qquad r\in\R.
 \label{eq:discrete-sobolev-norm}
\end{equation}
For nonnegative integral $r$, this norm is equivalent, uniformly in $h$, to the norm formed from the discrete $L^2$ norms of normalized finite differences of orders zero through $r$. Our first main result is the following.

\begin{theorem}[Convergence for exact initial data]
\label{thm:intro-main}
Let $B$ be a smooth solution of the Yang--Mills heat flow on $[0,T]\times\T^d$, let $\bar U_h(t)$ be the exact sample of $B(t)$, and let $V_h$ be the Wilson flow with $V_h(0)=\bar U_h(0)$. Put
\begin{equation}
 p_h=h^{-1}\Log V_h,\qquad c_h=h^{-1}\Log\bar U_h .
\end{equation}
Then for every $s\in\R$ there are $h_0,C>0$ such that $p_h$ and $c_h$ are defined on $[0,T]$ and
\begin{equation}
 \sup_{0\le t\le T}\norm{p_h(t)-c_h(t)}_{H_h^s}\le Ch^2,\qquad 0<h<h_0 .
\end{equation}
In particular, the link variables satisfy $\max\abs{V_h-\bar U_h}\le Ch^3$, uniformly on $[0,T]$.
\end{theorem}

The exact sample of a heat flow satisfies the Wilson equation up to a residual of order two. This consistency is known from the work of Ramos and Sint \cite[Section~3 and Appendix~B]{RamosSint2016}, who expanded the lattice flow equation in powers of the mesh size, and used reflection symmetries to exclude odd powers when the expansion is centered at the midpoint of the link. We give a short proof based on a closely related symmetry, with estimates in every discrete Sobolev norm. The main question is convergence, that is, how the residual accumulates in the solution over a finite time interval. To answer it we need a stability estimate that is uniform in the mesh size.

The difficulty in obtaining a uniform stability estimate stems from gauge invariance. The linearization of the continuum Yang--Mills heat equation has a degenerate principal symbol, with no diffusion in the longitudinal directions. The discrete counterpart has the same degeneracy. In the continuum, a gauge modification of the equation along the lines of the DeTurck trick \cite{DeTurck1983,Donaldson1985} restores parabolicity.

We prove stability in two ways. The first argument is a discrete version of the DeTurck trick. We add to the Wilson flow a gauge term that restores the missing diffusion, and vanishes at the reference connection, which is the exact sample of the continuum solution. The principal part of the resulting Wilson--DeTurck flow is the heat equation for the lattice Laplacian, and the remaining terms are of lower order, so stability follows from a parabolic energy estimate. The two flows differ only by a time-dependent gauge transformation, which stays close to the identity.

The second argument uses the Wilson flow itself, in the gauge of the initial data, which we call the initial gauge. The leading part of the force is $\delta_0$ applied to the discrete curvature, where $\delta_0$ is the flat discrete codifferential. Since $\delta_0\delta_0=0$, the longitudinal part of the force is of lower order. We use this to recover stability in the longitudinal directions, where there is no diffusion. This is the shortest route to \cref{thm:intro-main}. On the other hand, the Wilson--DeTurck flow gives smoothing in all directions, and remains stable at the scale-critical Sobolev index $r=d/2-1$ (\cref{thm:lower-stability}), whereas for non-Abelian Lie algebras the dissipation estimate in the initial gauge fails for $d/2-1\le r\le d/2$ (\cref{prop:transverse-obstruction}).

Time-dependent gauge transformations are also used in the perturbative analysis of the gradient flow \cite{LuscherWeisz2011}. Discrete versions of the DeTurck gauge have been used for lattice Langevin dynamics \cite{Shen2021,ChevyrevShen2026,ChevyrevQuShen2026}. A comparison of the Wilson flow with smooth continuum solutions is stated in the preprint \cite[Theorem~25.4]{AronowLopatto2026}. It is for $SU(2)$ on the three-dimensional torus, uses a gauge of DeTurck type and the maximum norm, and is of first order in the mesh size. Related numerical analysis of gauge discretizations includes Maxwell and Maxwell--Klein--Gordon equations \cite{ChristiansenHalvorsen2009,ChristiansenHalvorsen2011}, hyperbolic Yang--Mills equations \cite{ChristiansenWinther2006}, and time-dependent Ginzburg--Landau equations \cite{Du1998}.

The full convergence theorem (\cref{thm:main}) also covers perturbed initial data, whose error is added to the discretization error of order two. As consequences we obtain convergence of the same order for the Wilson action, for fixed coordinate Wilson loops, and for a continuum connection reconstructed from the lattice. An Abelian example shows that no gauge transformation can improve the order (\cref{rem:sharpness}).

For smooth initial data in dimensions two and three, global existence of the continuum flow follows from R\aa de \cite[Theorem~1]{Rade1992}. In dimension four, finite-time singularities were excluded by Waldron \cite{Waldron2019}. Thus the smooth-data convergence result applies to every finite time interval in these dimensions. In higher dimensions there are examples of finite-time blow-up on other manifolds \cite{Naito1994,Grotowski2001}.

Our second main result concerns approximations of higher order. For exact initial data, the difference between the normalized logarithms of the Wilson flow and of the exact sample of $B$, viewed at the link midpoints, has an expansion in even powers of $h$. The leading term is $h^2Z_2$, where $Z_2$ solves the linearized Yang--Mills heat equation at $B$, with an explicit forcing given by the residual of $B$ (see \eqref{eq:leading-correction}). Since the coefficients do not depend on the mesh, the leading terms can be eliminated by combining solutions on several meshes, which is known as Richardson extrapolation.

\begin{theorem}[Richardson extrapolation]
\label{thm:intro-richardson}
Let $B$ be as in \cref{thm:intro-main}. Let $n_0,\ldots,n_{m-1}$ be distinct positive integers, and put
\begin{equation}
 h_j=\frac{h}{n_j},\qquad w_j=\prod_{k\ne j}\frac{n_j^2}{n_j^2-n_k^2}.
 \label{eq:richardson-weights}
\end{equation}
On the lattice of mesh size $h_j$ let $V_{h_j}$ be the Wilson flow started from the exact sample of $B(0)$ for all $j$, or from the link variables $\exp\bigl(h_jB_i(0,x+\tfrac{h_j}2e_i)\bigr)$ for all $j$. Put $p_{h_j}=h_j^{-1}\Log V_{h_j}$, and let $\mathcal I_{h_j}$ be the trigonometric interpolation from the link midpoints. Then for every $s\in\R$ there are $h_0,C>0$ such that we have
\begin{equation}
 \sup_{0\le t\le T}\Bigl\|\sum_jw_j\mathcal I_{h_j}p_{h_j}(t)-B(t)\Bigr\|_{H^s}\le Ch^{2m},\qquad 0<h<h_0 .
\end{equation}
The same combinations of the Wilson actions of $V_{h_j}(t)$, and of the traces of transports around a fixed closed coordinate polygon that is represented exactly on all the lattices, approximate the Yang--Mills action and the corresponding trace for $B(t)$ with errors of order $h^{2m}$, uniformly on $[0,T]$.
\end{theorem}

The operator $\mathcal I_h$ turns the values on the links into a smooth connection on $\T^d$, and is defined in \eqref{eq:midpoint-trig-reconstruction}. For example, with the meshes $h$ and $h/2$ the extrapolated connection $(4\mathcal I_{h/2}p_{h/2}-\mathcal I_hp_h)/3$ has an error of order $h^4$. Thus the leading error is removed from the connection itself, and hence from the quantities computed from it, without changing the action or the flow equation. If the initial link variables are exact transports, then no additional initial data are needed, since the products of consecutive link variables on the mesh $h/2$ are exact samples on the mesh $h$ (\cref{rem:single-field}). For smooth initial connections this serves the same purpose as the Zeuthen flow \cite{RamosSint2016}, where the leading error is removed on a single mesh by modifying the flow equation (see also \cite{FodorEtAl2014}). Combinations of several action densities on a single mesh are used for a similar purpose in \cite{KamataSasaki2017}. The two methods are compared numerically in \cref{sec:example}. For configurations sampled from a lattice measure, the cutoff effects of the measure have to be taken into account as well.

The midpoint values are accurate only to order two, which is not sufficient for fourth-order methods on a single mesh, such as the Zeuthen flow. We therefore also give a simple formula for initial link variables of order four, which is based on a known Magnus method (\cref{prop:fourth-order-initial}).

This paper is organized as follows. In \cref{sec:geometry} we develop the continuum and lattice geometry, and construct the Wilson--DeTurck flow. We treat consistency in \cref{sec:consistency} and semilinear structure in \cref{sec:structure}. The two stability arguments, the convergence theorem, and its consequences for observables are in \cref{sec:convergence}. In \cref{sec:expansion} we derive the asymptotic expansions and the resulting extrapolation estimates. \Cref{sec:critical} contains the stability theory at the lower Sobolev indices, which is not needed in the preceding sections. The appendix contains the discrete Sobolev estimates. The proof of \cref{thm:intro-main} uses only the second stability argument. A reader interested mainly in this theorem can therefore skip \cref{sec:deturck,sec:modified-stability,sec:gauge-comparison}, and ignore the gauge term in \cref{sec:structure}.

\section{Geometric formulation of Wilson flow}
\label{sec:geometry}

We use parallel transport to relate the continuum and lattice connections, introduce logarithmic coordinates for the link variables, and then construct a gauge modification of the lattice flow. For the lattice we use the terminology of lattice gauge theory. The sites, links and plaquettes are the vertices, edges and square faces of the cubical lattice, and the group elements attached to the links are called link variables. We otherwise keep the terminology of differential geometry. In physics, a connection is called a gauge field or gauge potential, its curvature is the field strength, and the structure group $G$ is the gauge group. A lattice connection is thus a lattice gauge field, or a configuration of link variables, and the mesh size $h$ is the lattice spacing. The trace of the transport around a closed path is called a Wilson loop.

\subsection{Continuum Yang--Mills theory and parallel transport}
\label{sec:continuum}

Let $\T^d=(\R/\mathbb Z)^d$, $d\ge2$, and let $G\subset U(\nu)$ be a compact matrix Lie group with Lie algebra $\g\subset\mathfrak u(\nu)$. We use the inner product
\begin{equation}
 \ip{X}{Y}=-\tr(XY)
 \label{eq:lie-inner-product}
\end{equation}
on $\g$ (the trace is real since $X,Y$ are skew-Hermitian). We write $\Log$ for the local inverse of the matrix exponential near the identity. We work on the trivial principal $G$-bundle over $\T^d$, with its standard global trivialization. For a $\g$-valued connection one-form $B$ we use the curvature, covariant exterior derivative, and codifferential
\begin{equation}
 F_B=dB+B\wedge B,\qquad d_B=d+[B,\cdot],\qquad \delta_B=d_B^*.
 \label{eq:curvature-covder}
\end{equation}
Products of forms use matrix multiplication, and for a $k$-form $\omega$ we set $[B,\omega]=B\wedge\omega-(-1)^k\omega\wedge B$. The adjoint is for the flat $L^2$ metric, with the norm on forms summed over increasing indices. The Yang--Mills action is $S(B)=\frac12\norm{F_B}_{L^2}^2$. The differential of the curvature map is $v\mapsto d_Bv$, so the first variation of the action is
\begin{equation}
 DS(B)[v]=\ip{F_B}{d_Bv}_{L^2}=\ip{\delta_BF_B}{v}_{L^2}.
\end{equation}
We write $J(B)=\delta_BF_B$ for the Yang--Mills force. Thus the Yang--Mills heat flow is
\begin{equation}
 \dot B=-\delta_BF_B.
 \label{eq:YM-flow}
\end{equation}
Along this flow, $\frac{\dd}{\dd t}S(B(t))=-\norm{\delta_BF_B}_{L^2}^2$. We fix a smooth solution $B$ on $[0,T]$. Constants in the estimates may depend on finitely many of its derivatives.

For a piecewise smooth path $\gamma:[0,\ell]\to\T^d$, we take parallel transport from the terminal fibre to the initial fibre. Thus $U(s)$, the transport from $\gamma(s)$ to $\gamma(0)$, satisfies
\begin{equation}
 U'(s)=U(s)B_{\gamma(s)}(\gamma'(s)),\qquad U(0)=I,
 \label{eq:transport-ode}
\end{equation}
or equivalently $U^{-1}dU=\gamma^*B$ on the parameter interval. We write $U_B(\gamma)=U(\ell)$, and $U_B(x,y)$ for transport from $y$ to $x$ along a specified straight segment. If $\gamma\eta$ denotes traversal of $\gamma$ followed by $\eta$, then $U_B(\gamma\eta)=U_B(\gamma)U_B(\eta)$ and $U_B(\gamma^{-1})=U_B(\gamma)^{-1}$. For a smooth gauge transformation $g:\T^d\to G$, let $B^g$ denote the transformed connection one-form. Then we have
\begin{equation}
 B^g=g^{-1}Bg+g^{-1}dg,\qquad
 U_{B^g}(\gamma)=g(\gamma(0))^{-1}U_B(\gamma)g(\gamma(\ell)).
\end{equation}

For fixed $\gamma$, we differentiate $B\mapsto U_B(\gamma)$ using right translation $V\mapsto VU^{-1}$ from $T_UG$ to $\g$. With our transport convention the resulting Lie algebra element is based at the initial point of the path.

For a smooth $\g$-valued one-form $v$, let $U_\eps(s)$ be the transport for $B+\eps v$, and put $V(s)=\pa_\eps U_\eps(s)\big|_{\eps=0}$. Differentiating \eqref{eq:transport-ode} gives $\pa_s(VU^{-1})=\Ad_U v(\gamma')$, where $\Ad_U X=UXU^{-1}$. Since $V(0)=0$, integration yields
\begin{equation}
 D_B U_B(\gamma)[v]\,U_B(\gamma)^{-1}
    =\int_0^\ell \Ad_{U(s)}v_{\gamma(s)}(\gamma'(s))\,\dd s.
 \label{eq:holonomy-variation-integral}
\end{equation}
The integral transports the values of $v$ to the initial point before adding them.

\subsection{Lattice geometry and Wilson flow}
\label{sec:lattice}

We now define lattice counterparts of the covariant derivative, the curvature and the Yang--Mills action, and show that the gradient of the Wilson action has the same form as the Yang--Mills force. The lattice connection itself is a group-valued link field. Its velocity and the force will be represented by Lie-algebra-valued link fields, and the link variables will enter the force only through the plaquette holonomies and the covariant differences.

Write $\Lambda_h=(\mathbb Z/N\mathbb Z)^d$, $h=N^{-1}$, and identify $n\in\Lambda_h$ with $hn\in\T^d$. A lattice connection $U$ consists of a matrix $U_e\in G$ for each positive link $e=(n,i)$, with source $s(e)=n$ and target $t(e)=n+e_i$, where $e_i$ is the $i$th coordinate unit vector. We write $U_i(n)=U_e$ and extend to reversed links by inversion and to paths by multiplication in the order of traversal. A gauge transformation $g:\Lambda_h\to G$ acts by
\begin{equation}
 U_e^g=g_{s(e)}^{-1}U_e g_{t(e)}.
 \label{eq:lattice-gauge}
\end{equation}
We represent a tangent vector $\dot U$ by the Lie-algebra-valued link field $X$ with components $X_e=h^{-1}\dot U_e U_e^{-1}$. Right translation identifies $T_{U_e}G$ with the Lie algebra at the source of the link, so by \eqref{eq:lattice-gauge} the transformed tangent field has components $X_e^g=g_{s(e)}^{-1}X_e g_{s(e)}$. Thus the components $X_i(n)$ are based at the single site $n$. Division by $h$ compensates for the link length. We call this identification the normalized tangent frame.

Parallel transport along the positive lattice links defines the exact sampling map
\begin{equation}
 \mathcal A_h:\Omega^1(\T^d;\g)\longrightarrow G^{\Lambda_h\times\{1,\ldots,d\}},
 \qquad (\mathcal A_h(B))_i(n)=U_B(hn,hn+he_i).
\end{equation}
For Abelian $G$, we have $U_B(\gamma)=\exp(\int_\gamma B)$, so $\mathcal A_h$ is the exponential of the de Rham map. In the normalized tangent frame its differential is
\begin{equation}
 A_{B,h}v=h^{-1}D\mathcal A_h(B)[v]\mathcal A_h(B)^{-1}.
 \label{eq:covariant-average-def}
\end{equation}
Applying \eqref{eq:holonomy-variation-integral} to the segment $x+\theta he_i$, $0\le\theta\le1$, where $x=hn$, we obtain
\begin{equation}
 (A_{B,h}v)_i(n)=\int_0^1\Ad_{U_B(x,x+\theta he_i)}v_i(x+\theta he_i)\,\dd\theta.
\end{equation}
Thus $A_{B,h}$ averages the components of $v$ along the links after transport to their sources. For smooth $B$ and $v$, $(A_{B,h}v)_i(n)=v_i(hn)+O(h)$ as $h\to0$. For a time-dependent exact sample $U=\mathcal A_h(B)$, the chain rule gives $\dot U=D\mathcal A_h(B)[\dot B]$. In the normalized tangent frame this becomes
\begin{equation}
 h^{-1}\dot U U^{-1}=A_{B,h}\dot B.
 \label{eq:holonomy-variation}
\end{equation}
We use lattice fields of degree $k$ with values in $\g\otimes\Lambda^k(\R^d)^*$, or more generally with complex matrix coefficients. The components $u_{i_1\ldots i_k}(n)$ are antisymmetric in their coordinate indices and, in every degree, are based at the site $n$. Fields of degree zero, one and two are also called site, link and plaquette fields, since the components $u(n)$, $u_i(n)$ and $u_{ij}(n)$ belong to a site, a link and a plaquette, respectively. On complex matrices we use the real Frobenius inner product $\operatorname{Re}\tr(M^*N)$, which restricts to \eqref{eq:lie-inner-product} on $\g$, and the associated Hilbert--Schmidt norm $\norm{M}_{\mathrm{HS}}^2=\tr(M^*M)$. The inner product on lattice fields is
\begin{equation}
 \ip{u}{v}_h=h^d\sum_{n,I}\ip{u_I(n)}{v_I(n)},
 \label{eq:link-metric}
\end{equation}
where $I$ ranges over increasing $k$-tuples of coordinate indices, and its norm is denoted by $\norm{\cdot}_h$. This inner product is invariant under conjugation at each site. For link fields it defines, through the normalized tangent frame, a gauge-invariant Riemannian metric on the space of lattice connections.

Let $T_ju(n)=u(n+e_j)$ be the ordinary shift. Its covariant counterpart and the corresponding differences are
\begin{equation}
 \mathcal T_{U,j}=\Ad_{U_j}T_j,\qquad
 \nabla_{U,j}^+=h^{-1}(\mathcal T_{U,j}-I),\qquad
 \nabla_{U,j}^-=h^{-1}(I-\mathcal T_{U,j}^{-1}).
 \label{eq:covariant-shifts}
\end{equation}
These operators act on each component of a lattice field separately. Explicitly, we have
\begin{equation}
 (\mathcal T_{U,j}u)(n)=U_j(n)\,u(n+e_j)\,U_j(n)^{-1},
\end{equation}
so the covariant shift transports the value at $n+e_j$ to $n$. Since the ordinary shift and each adjoint action preserve the inner product \eqref{eq:link-metric}, we have $\mathcal T_{U,j}^\dagger=\mathcal T_{U,j}^{-1}$, and hence $(\nabla_{U,j}^+)^\dagger=-\nabla_{U,j}^-$. Write $E_j=e^j\wedge(\cdot)$ and $I_j=\iota_{e_j}$, where $e^j$ is the coordinate covector dual to $e_j$. Then $E_j^\dagger=I_j$. We define the covariant exterior difference and compute its adjoint:
\begin{equation}
 d_{U,h}=\sum_j E_j\nabla_{U,j}^+,\qquad
 \delta_{U,h}=d_{U,h}^\dagger=-\sum_j I_j\nabla_{U,j}^-.
 \label{eq:covariant-delta}
\end{equation}
For a link field $u$, this means $(d_{U,h}u)_{ij}=\nabla_{U,i}^+u_j-\nabla_{U,j}^+u_i$ and $\delta_{U,h}u=-\sum_j\nabla_{U,j}^-u_j$.

On site fields, the operator $d_{U,h}$ describes how infinitesimal gauge transformations act on the connection. A $\g$-valued site field $\varphi$ generates the gauge transformations $g=\exp(t\varphi)$, which move $U$ along its gauge orbit. Differentiating \eqref{eq:lattice-gauge} at $t=0$, we find that the velocity of $U^g$ in the normalized tangent frame has the components $h^{-1}(\Ad_{U_i}T_i\varphi-\varphi)=\nabla_{U,i}^+\varphi$. Thus $d_{U,h}\varphi$ is the tangent vector generated by $\varphi$, and the tangent space of the gauge orbit at $U$ consists of all such vectors.

At the identity connection we write $\pa_{j,h}^\pm=\nabla_{I,j}^\pm$ for the ordinary normalized differences and set $d_0=d_{I,h}=\sum_j E_j\pa_{j,h}^+$ and $\delta_0=d_0^\dagger=-\sum_j I_j\pa_{j,h}^-$. The commutation of ordinary shifts and the anticommutation relations for exterior multiplication and contraction give the flat Hodge identity
\begin{equation}
 \delta_0d_0+d_0\delta_0=-\sum_j\pa_{j,h}^-\pa_{j,h}^+=\Delta_h,
 \label{eq:hodge-identity-operator}
\end{equation}
where $\Delta_h$ is the ordinary nonnegative lattice Laplacian.

The two paths from $n$ to $n+e_i+e_j$ along a coordinate square give transports $V_{ij}=U_iT_iU_j$ and $V_{ji}=U_jT_jU_i$. Their multiplicative and additive comparisons are
\begin{equation}
 P_{ij}=V_{ij}V_{ji}^{-1},\qquad C_{ij}=h^{-2}(V_{ij}-V_{ji}),
 \label{eq:plaquette}
\end{equation}
where $P_{ij}$ is the plaquette holonomy based at $n$ in orientation $(i,j)$. The endpoint curvature $C_{ij}$, like the transports $V_{ij}$ and $V_{ji}$, maps the fibre at $n+e_i+e_j$ to the fibre at $n$. Under \eqref{eq:lattice-gauge}, $P_{ij}$ transforms by conjugation at $n$ and $C_{ij}$ by the two endpoint actions. Thus the values of $C$ have two base points, whereas the covariant differences are meant for values based at a single site. We treat $C$ as an array of matrices, antisymmetric in $i,j$. Its norm \eqref{eq:link-metric} is gauge invariant, since the endpoint actions are unitary. Returning to $n$ along the second path, we obtain
\begin{equation}
 P_{ij}-I=h^2 C_{ij}V_{ji}^{-1}.
 \label{eq:endpoint-curvature}
\end{equation}
Related endpoint expressions arise in discrete differential calculus on graphs \cite{DimakisMullerHoissen1994}.

The plaquette holonomy also measures the failure of $d_{U,h}^2$ to vanish. Since $\mathcal T_{U,i}\mathcal T_{U,j}=\Ad_{V_{ij}}T_iT_j$, for site fields $\varphi$ we have
\begin{equation}
 (d_{U,h}^2\varphi)_{ij}=h^{-2}(\Ad_{P_{ij}}-I)\Ad_{V_{ji}}T_iT_j\varphi,
\end{equation}
which is the lattice counterpart of $d_B^2\varphi=[F_B,\varphi]$.

\begin{figure}[htbp]
\centering
\begin{minipage}[c]{0.47\linewidth}
\centering
\begin{tikzpicture}[>=Stealth,thick,font=\small]
 \coordinate (a) at (0,0);
 \coordinate (b) at (0,2.35);
 \coordinate (c) at (2.35,2.35);
 \coordinate (d) at (2.35,0);
 \draw[linkblue,->,shorten >=3pt] (a)--(b) node[midway,left] {$U_i$};
 \draw[linkblue,->,shorten >=3pt] (b)--(c) node[midway,above] {$T_iU_j$};
 \draw[black!70,dashed,->,shorten >=3pt] (a)--(d) node[midway,below] {$U_j$};
 \draw[black!70,dashed,->,shorten >=3pt] (d)--(c) node[midway,right] {$T_jU_i$};
 \foreach \p in {a,b,c,d}{\fill[black] (\p) circle (1.7pt);}
 \node[below left=2pt] at (a) {$n$};
 \node[above left=2pt] at (b) {$n+e_i$};
 \node[below right=2pt] at (d) {$n+e_j$};
 \node[above right=2pt] at (c) {$n+e_i+e_j$};
 \node[text=linkblue] at (.73,1.78) {$V_{ij}$};
 \node[text=black!70] at (1.62,.57) {$V_{ji}$};
\end{tikzpicture}

\small (a)
\end{minipage}\hfill
\begin{minipage}[c]{0.47\linewidth}
\centering
\begin{tikzpicture}[>=Stealth,thick,font=\small]
 \coordinate (a) at (0,0);
 \coordinate (b) at (0,2.5);
 \coordinate (c) at (2.5,2.5);
 \coordinate (d) at (2.5,0);
 \coordinate (p) at (-2.5,0);
 \coordinate (q) at (-2.5,2.5);
 \draw[linkblue,->,shorten >=3pt] (b)--(c);
 \draw[linkblue,->,shorten >=3pt] (c)--(d);
 \draw[linkblue,->,shorten >=3pt] (d)--(a);
 \draw[black!70,dashed,->,shorten >=3pt] (b)--(q);
 \draw[black!70,dashed,->,shorten >=3pt] (q)--(p);
 \draw[black!70,dashed,->,shorten >=3pt] (p)--(a);
 \draw[black,very thick,->,shorten >=3pt] (a)--(b) node[midway,right] {$U_i$};
 \foreach \p in {a,b,c,d,p,q}{\fill[black] (\p) circle (1.7pt);}
 \node[below=2pt] at (a) {$n$};
 \node[above=2pt] at (b) {$n+e_i$};
 \node[text=linkblue] at (1.42,1.25) {$L^+_{h,ij}$};
 \node[text=black!70] at (-1.25,1.25) {$L^-_{h,ij}$};
\end{tikzpicture}

\small (b)
\end{minipage}
\caption{(a) Paths defining $C_{ij}$ and $P_{ij}$. (b) Adjacent plaquette loops.}
\label{fig:plaquette-staples}
\end{figure}
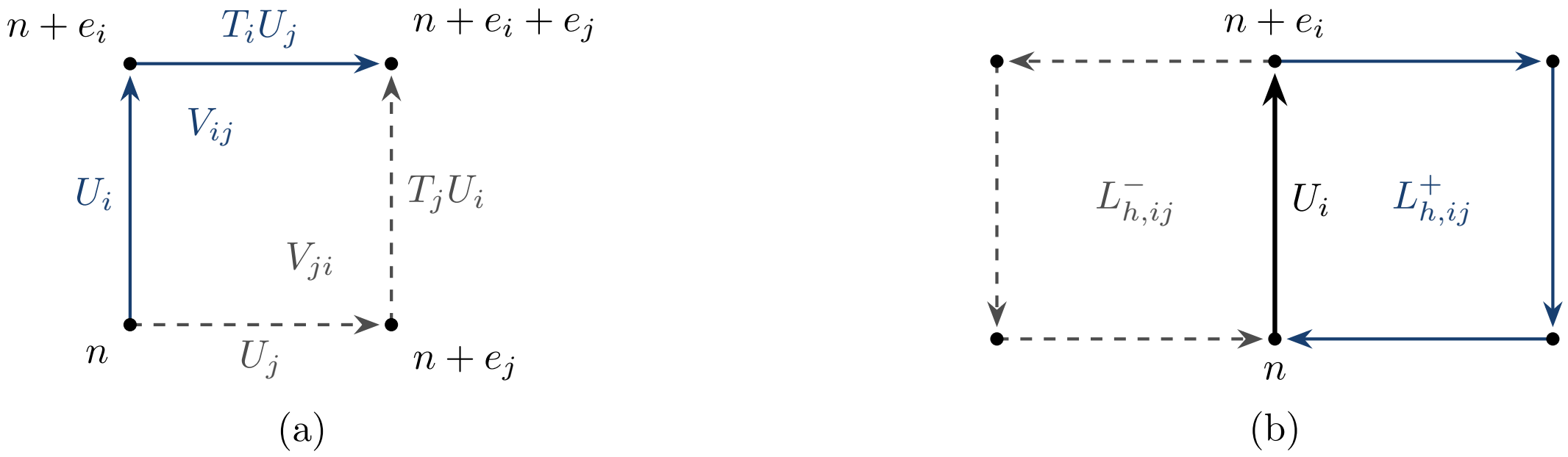

\Cref{fig:plaquette-staples}(b) shows the two adjacent plaquette loops in the $ij$-plane that start with the same directed link. The remaining three links of each loop form a staple.

Write $a=h^{-1}(U-I)$ for the normalized matrix increment of a lattice connection. Expanding $U_iT_iU_j=(I+ha_i)(I+hT_i a_j)$ and subtracting the corresponding expression with $i,j$ interchanged, we obtain
\begin{equation}
 C_{ij}=\pa_{i,h}^+a_j-\pa_{j,h}^+a_i+a_iT_i a_j-a_jT_j a_i.
\end{equation}
This suggests the shifted product $(a\wedge_h z)_{ij}=a_iT_i z_j-a_jT_j z_i$ for matrix-valued link fields. With this notation we have the exact identity
\begin{equation}
 C=d_0a+a\wedge_h a.
 \label{eq:endpoint-quadratic}
\end{equation}
This is the discrete counterpart of the curvature formula $F_B=dB+B\wedge B$ in \eqref{eq:curvature-covder}.

Let $\pi$ denote the orthogonal projection of complex matrices onto $\g$ for the real Frobenius inner product. Thus $\pi(I)=0$, $\pi(M^*)=-\pi(M)$, and $\pi$ commutes with adjoint actions of $G$. We define the projected curvature by
\begin{equation}
 F_{U,h,ij}=h^{-2}\pi(P_{ij})=\pi(C_{ij}V_{ji}^{-1}).
 \label{eq:projected-curvature}
\end{equation}
Since $P_{ji}=P_{ij}^{-1}=P_{ij}^*$, we have $F_{U,h,ji}=-F_{U,h,ij}$. Thus $F_{U,h}$ is a $\g$-valued plaquette field. The projection also removes the choice of the return path, since $\pi(C_{ij}V_{ij}^{-1})=h^{-2}\pi(I-P_{ij}^*)=F_{U,h,ij}$.

\begin{example}[Unitary groups]
For $G=U(\nu)$ the projection is given by $\pi(M)=\frac12(M-M^*)$. For $G=SU(\nu)$, we also subtract the scalar part of this skew-Hermitian matrix, obtaining
\begin{equation}
 \pi(M)=\tfrac12(M-M^*)-\tfrac{1}{2\nu}\tr(M-M^*)I.
\end{equation}
In particular, for $U(1)$ a plaquette $P=e^{i\theta}$ has projected curvature $i h^{-2}\sin\theta$.
\end{example}

We now turn to the action. For $M\in G$ the Wilson density is
\begin{equation}
 w(M)=\tfrac12\norm{I-M}_{\mathrm{HS}}^2=\nu-\operatorname{Re}\tr M.
 \label{eq:wilson-density}
\end{equation}
The Wilson action is half the squared norm of the endpoint curvature, since the closing transports are unitary:
\begin{equation}
 S_h^W(U)=h^{d-4}\sum_p w(P_p)=\tfrac12\norm{C}_h^2.
 \label{eq:endpoint-energy}
\end{equation}
The plaquette sum runs over $p=(n,i,j)$ with $i<j$. Both expressions make gauge invariance manifest.

To compute the first variation of the Wilson action, we need the change in plaquette holonomies induced by a normalized tangent field $X=h^{-1}\dot U U^{-1}$. In analogy with the scaling of the curvature, we write $(\mathcal P_{U,h} X)_{ij}=h^{-2}\dot P_{ij} P_{ij}^{-1}$, $i<j$, for the normalized differential of the plaquette map. Differentiating the two paths in \eqref{eq:plaquette} gives
\begin{equation}
 (\mathcal P_{U,h} X)_{ij}=(d_{U,h}X)_{ij}
   +h^{-1}(I-\Ad_{P_{ij}})(\mathcal T_{U,j}X_i+X_j).
 \label{eq:plaquette-differential}
\end{equation}
Indeed, $h^{-1}\dot V_{ij}V_{ij}^{-1}=X_i+\mathcal T_{U,i}X_j$, and the differential of $V_{ij}V_{ji}^{-1}$ subtracts the adjoint transform of the corresponding expression for $V_{ji}$. The curvature term in \eqref{eq:plaquette-differential} drops out of the first variation of the action.

\begin{lemma}[Wilson gradient]
\label{lem:edge-force}
For a lattice connection $U$, let $J_h^W(U)$ be the gradient of the Wilson action in the normalized tangent frame, characterized by $\dot S_h^W=\ip{J_h^W(U)}{X}_h$ for every normalized tangent field $X$. Then we have
\begin{equation}
 J_h^W(U)=\delta_{U,h}F_{U,h}.
 \label{eq:covariant-force}
\end{equation}
\end{lemma}

\begin{proof}
The right-translated gradient of $w$ is $\pi(M)$, since the derivative of $w(e^{\eps\xi}M)$ at zero is $-\operatorname{Re}\tr(\xi M)=\ip{\pi(M)}{\xi}$. By the equivariance of $\pi$, we have $\Ad_{P_{ij}}F_{U,h,ij}=F_{U,h,ij}$. The chain rule and \eqref{eq:plaquette-differential} yield
\begin{equation}
 \dot S_h^W=\ip{F_{U,h}}{\mathcal P_{U,h} X}_h
   =\ip{F_{U,h}}{d_{U,h}X}_h=\ip{\delta_{U,h}F_{U,h}}{X}_h.
\end{equation}
Since $X$ is arbitrary, this proves \eqref{eq:covariant-force}.
\end{proof}

The negative gradient flow of $S_h^W$ with respect to the metric induced by \eqref{eq:link-metric} takes the same covariant form as \eqref{eq:YM-flow}:
\begin{equation}
 h^{-1}\dot U U^{-1}=-\delta_{U,h}F_{U,h}.
 \label{eq:wilson-flow}
\end{equation}
The vector field is smooth on a compact configuration space, so the flow exists globally. The force is gauge covariant by gauge invariance of the action and of the induced Riemannian metric. Pairing the force with $d_{U,h}\varphi$ gives zero by gauge invariance of the action, whence $\delta_{U,h}^2F_{U,h}=0$.

\begin{remark}[L\"uscher's normalization]
Let $\Omega_e$ be the sum of the transports along the $2(d-1)$ staples that complete the adjacent plaquette loops after traversing $e$ (see \cref{fig:plaquette-staples}(b)). Expanding the codifferential in \eqref{eq:covariant-force} gives $J_h^W(U)_e=h^{-3}\pi(U_e\Omega_e)$. For $G=SU(\nu)$, L\"uscher's action counts both orientations of each plaquette, $S_L=2g_0^{-2}\sum_pw(P_p)$, and its gradient in his notation is $g_0^2\partial_eS_L=\pi(U_e\Omega_e)$. Hence the parameter $t$ in \eqref{eq:wilson-flow} and his lattice-unit flow parameter $t_L$ are related by $t=h^2t_L$ (cf.\ \cite{Luscher2010}).
\end{remark}

\subsection{Logarithmic coordinates}
\label{sec:log-coordinates}

We will need to compare the Wilson flow, or its modification, with a prescribed time-dependent reference connection. 
We do this in logarithmic coordinates, where both are represented by link fields with values in the Lie algebra.

Let $\bar U$ be a differentiable family of lattice connections whose link variables lie in the logarithm neighborhood of the identity. In the convergence problem the reference is $\bar U=\mathcal A_h(B)$. We use normalized logarithmic coordinates
\begin{equation}
 W=e^{hb},\qquad \bar U=e^{hc},\qquad c=h^{-1}\Log\bar U.
 \label{eq:reference-c}
\end{equation}
For the exact reference, integrating \eqref{eq:transport-ode} shows that the link variables are within $O(h)$ of the identity uniformly on $[0,T]$.

We denote by $\dexp_X:\g\to\g$ the differential of the exponential map $\exp:\g\to G$ at $X$, right translated to the identity, so that $\dexp_XY=(D\exp(X)[Y])e^{-X}$. The standard integral formula is
\begin{equation}
 \dexp_X=\int_0^1e^{\theta\ad_X}\,\dd\theta,\qquad \ad_XY=[X,Y].
\end{equation}
Since $\dexp_0=I$, the inverse $\dexp_X^{-1}$ is analytic near zero. In particular $h^{-1}\dot W W^{-1}=\dexp_{hb}\dot b$. Thus in logarithmic coordinates the Wilson flow \eqref{eq:wilson-flow} is
\begin{equation}
 \dot b=\mathcal V_h^W(b)=-\dexp_{hb}^{-1}J_h^W(e^{hb}).
\end{equation}
All logarithms and inverse exponential differentials are taken in fixed neighborhoods of the identity where the respective maps are analytic. The stability arguments will keep the solutions in these neighborhoods.

\subsection{Moving-reference gauge modification}
\label{sec:deturck}

We would like to estimate the difference $b-c$ by a parabolic energy argument. However, the linearization of the Wilson equation at the identity connection is $\dot b=-\delta_0d_0b$, which gives no dissipation on discrete gradients. By the flat Hodge identity \eqref{eq:hodge-identity-operator}, the missing part of the Laplacian is $d_0\delta_0$. As in the DeTurck trick \cite{DeTurck1983,Donaldson1985}, we supply it by a gauge term with linear part $-d_0\delta_0(b-c)$. This term vanishes at the reference, and hence does not change its residual. It has to be tangent to the gauge orbits, so that the original flow can be recovered by a time-dependent gauge transformation.

We first establish the relation between a lattice flow and its modification by a gauge velocity. For this construction only, let $J_h$ denote an arbitrary smooth force with values in normalized $\g$-valued tangent fields, satisfying the covariance law
\begin{equation}
 J_h(U^g)_e=\Ad_{g_{s(e)}^{-1}}J_h(U)_e.
 \label{eq:force-covariance}
\end{equation}
The associated flow is
\begin{equation}
 h^{-1}\dot U U^{-1}=-J_h(U).
 \label{eq:force-flow}
\end{equation}
The Wilson force satisfies this covariance law. For time-dependent $q$ and $W=V^q$, differentiation of \eqref{eq:lattice-gauge} gives
\begin{equation}
 h^{-1}\dot W W^{-1}=\Ad_{q^{-1}}(h^{-1}\dot V V^{-1})+d_{W,h}(q^{-1}\dot q),
 \label{eq:gauge-diff}
\end{equation}
where the adjoint action on link fields is at their sources.

\begin{proposition}[Exact gauge-back]
\label{prop:gauge-back}
Let $\Theta(W;t)$ be a function defined on an open subset of the product of the lattice configuration space and the time interval, with values in $\g$-valued site fields, that is differentiable in $W$ and continuous together with its derivative in $W$. If $W$ solves
\begin{equation}
 h^{-1}\dot W W^{-1}=-J_h(W)+d_{W,h}\Theta(W;t),
 \label{eq:modified-flow}
\end{equation}
then $V=W^{q^{-1}}$ solves \eqref{eq:force-flow} with $V(0)=W(0)$, where $q$ solves
\begin{equation}
 q^{-1}\dot q=\Theta(W;t),\qquad q(0)=I.
 \label{eq:gauge-back-ode}
\end{equation}
Conversely, for a solution $V$ of \eqref{eq:force-flow}, solving \eqref{eq:gauge-back-ode} with $W=V^{q}$ yields a solution of \eqref{eq:modified-flow} as long as the gauge velocity $\Theta$ is defined there.
\end{proposition}

\begin{proof}
Substitute \eqref{eq:gauge-back-ode} into \eqref{eq:gauge-diff} and use \eqref{eq:force-covariance}. For prescribed $W$ the equation at each site is linear in $q$ with a Lie-algebra-valued coefficient, and its solution stays in $G$ on the interval of definition of $W$ and $\Theta$. For prescribed $V$, \eqref{eq:gauge-back-ode} with $W=V^q$ is an ordinary differential equation for $q$ on the group $G^{\Lambda_h}$ of gauge transformations. Its right-hand side is continuous, and Lipschitz in $q$ locally uniformly in time, so it has a unique local solution, and \eqref{eq:gauge-diff} gives \eqref{eq:modified-flow}.
\end{proof}

We now return to the Wilson force $J_h^W$ and the logarithmic coordinates \eqref{eq:reference-c}. The site field $\Theta=-\delta_0(b-c)$ is a smooth function of $W$ in the logarithm neighborhood, and vanishes when $W=\bar U$. The resulting flow, which we call the \emph{Wilson--DeTurck flow}, is
\begin{equation}
 h^{-1}\dot W W^{-1}=-J_h^W(W)-d_{W,h}\delta_0(b-c).
 \label{eq:deturck-flow}
\end{equation}
The first term on the right is $-\delta_{W,h}F_{W,h}$, and the second has the desired linear part $-d_0\delta_0(b-c)$. By \cref{prop:gauge-back}, $W$ is related to the solution of the Wilson flow with the same initial value by a time-dependent gauge transformation. In logarithmic coordinates \eqref{eq:deturck-flow} is
\begin{equation}
 \dot b=\mathcal V_h(b;t)=-\dexp_{hb}^{-1}\bigl(J_h^W(W)+d_{W,h}\delta_0(b-c)\bigr).
 \label{eq:b-flow}
\end{equation}

\begin{remark}[A covariant gauge term]
\label{rem:covariant-gauge-term}
One can also take $\Theta=-\delta_{\bar U,h}s$ with the relative logarithm $s=h^{-1}\Log(W\bar U^{-1})$. Under a simultaneous time-independent gauge transformation of $W$ and $\bar U$, the field $s$ transforms by conjugation at the source of the link, so the modified flow is covariant under such transformations. The linear part of $\Theta$ is again $-\delta_0(b-c)$, and the stability argument needs only minor changes. We use the linear expression since the covariance is not needed below.
\end{remark}

\section{Consistency of Wilson flow}
\label{sec:consistency}

\subsection{Force consistency}

Let $B(t)$ be a smooth solution of the Yang--Mills heat equation and insert its exact lattice sample $\bar U=\mathcal A_h(B)$ into the Wilson equation. By \eqref{eq:holonomy-variation} and the continuum equation $\dot B=-J$, where $J=J(B)$, the residual in the normalized tangent frame is
\begin{equation}
 h^{-1}\dot{\bar U}\bar U^{-1}+J_h^W(\bar U)
 =J_h^W(\mathcal A_h(B))-A_{B,h}J.
\end{equation}
Both terms on the right converge to $J$ as $h\to0$. We will show that their difference is $O(h^2)$, by comparing them at the midpoint of the link. The argument applies to arbitrary smooth connections $B$, with bounds uniform on bounded smooth families.

For the consistency analysis we regard the local expressions of \cref{sec:lattice} as functions of an arbitrary base point $x$ and of a real number $h$, the displacement along the coordinate axes, by setting
\begin{equation}
 U_i(h,x)=U_B(x,x+he_i),\qquad T_jv(x)=v(x+he_j).
\end{equation}
We use the same notation for these extensions, recovering the lattice expressions by setting $h=N^{-1}$ and $x=hn$. For negative $h$ the point $x+he_i$ lies on the other side of $x$, so that for instance a forward difference turns into a backward difference. We allow negative $h$ in order to have functions that are smooth in a neighborhood of $h=0$, and to study their Taylor expansions there. Smooth parameter dependence in the parallel transport equation \eqref{eq:transport-ode}, rescaled to the interval $[0,1]$, gives smoothness of the transports along the links in $h$, $x$, and smooth family parameters, including through $h=0$. The same holds for their shifted values and finite products. We first show that the normalized curvature and force extend smoothly through $h=0$, with the corresponding continuum quantities as their values at zero.

The covariant shift of \eqref{eq:covariant-shifts} extends to a family of translations parametrized by a real step $s$. For a smooth $\g$-valued function $v$, set
\begin{equation}
 \mathcal T_{B,j}(s)v(x)=\Ad_{U_B(x,x+se_j)}v(x+se_j),
\end{equation}
and let $D_j=\pa_j+\ad_{B_j}$ be the corresponding covariant derivative. In particular, $\mathcal T_{U,j}=\mathcal T_{B,j}(h)$ in the extended lattice calculus. Composition of parallel transports along a coordinate line gives
\begin{equation}
 \mathcal T_{B,j}(s+t)=\mathcal T_{B,j}(s)\mathcal T_{B,j}(t).
\end{equation}
Differentiating with respect to $s$, using \eqref{eq:transport-ode}, we obtain
\begin{equation}
 \frac{\dd}{\dd s}\mathcal T_{B,j}(s)v=\mathcal T_{B,j}(s)D_jv.
\end{equation}
The translations are $L^2$ isometries with adjoint $\mathcal T_{B,j}(-s)$. Using $\nabla_{U,j}^-=h^{-1}(I-\mathcal T_{B,j}(-h))$, the fundamental theorem of calculus, and \eqref{eq:covariant-average-def}, we obtain
\begin{equation}
 \nabla_{U,j}^-=\int_0^1\mathcal T_{B,j}(-\theta h)D_j\,\dd\theta,
 \qquad A_{B,j,h}=\int_0^1\mathcal T_{B,j}(\theta h)\,\dd\theta.
 \label{eq:covariant-average}
\end{equation}
Applied to smooth fields, these expressions extend smoothly through $h=0$, with values $D_j$ and $I$, respectively.

The normalized matrix increment has the integral representation
\begin{equation}
 a_i(h,x)=\frac{U_i(h,x)-I}{h}
 =\int_0^1 U_B(x,x+\theta he_i)B_i(x+\theta he_i)\,\dd\theta .
\end{equation}
Thus $a_i$ is smooth with $a_i(0,x)=B_i(x)$. For the forward differences in \eqref{eq:endpoint-quadratic}, the fundamental theorem of calculus gives
\begin{equation}
 \pa_{i,h}^+a_j(h,x)=\frac{a_j(h,x+he_i)-a_j(h,x)}{h}
 =\int_0^1\pa_i a_j(h,x+\theta he_i)\,\dd\theta.
\end{equation}
The right-hand side is smooth through $h=0$, with value $\pa_i B_j(x)$. The shifted products in \eqref{eq:endpoint-quadratic} are smooth as well, so $C$ extends smoothly with
\begin{equation}
 C_{ij}(0,x)=\pa_iB_j(x)-\pa_jB_i(x)+[B_i(x),B_j(x)]=(F_B)_{ij}(x).
\end{equation}
The projected curvature $F_{U,h,ij}=\pi(C_{ij}V_{ji}^{-1})$ therefore extends smoothly as well. At $h=0$ we have $V_{ji}=I$, and since $(F_B)_{ij}\in\g$, the value of the projected curvature at zero is $\pi((F_B)_{ij})=(F_B)_{ij}$.

For $h\ne0$, we extend the Wilson force to arbitrary base points by setting
\begin{equation}
 \mathcal J_{h,i}(B;x)=\sum_{j\ne i}(\nabla_{U,j}^-F_{U,h,ij})(x).
 \label{eq:based-force}
\end{equation}
By \eqref{eq:covariant-force} and \eqref{eq:covariant-delta}, on the original lattice we have
\begin{equation}
 \mathcal J_{h,i}(B;hn)=\bigl(J_h^W(\mathcal A_h(B))\bigr)_i(n).
\end{equation}
By \eqref{eq:covariant-average} and the smoothness of the projected curvature, $\mathcal J_h$ extends smoothly through $h=0$. Since $d_B=\sum_j E_jD_j$ and $E_j^*=I_j$, periodic integration by parts and invariance of the Lie algebra inner product give $\delta_B=-\sum_j I_jD_j$ on smooth forms. Consequently, at $h=0$ we have
\begin{equation}
 \mathcal J_{0,i}(B;x)=\sum_{j\ne i}D_j(F_B)_{ij}(x)=J_i(x).
\end{equation}

Thus for a solution $B$ of the Yang--Mills heat equation, the residual in the Wilson equation is obtained by sampling $\mathcal J_h(B)-A_{B,h}J$. To estimate this difference, we transport both terms to the midpoint of the link. We will show that the resulting expressions do not change when $h$ is replaced by $-h$. Since they are smooth through $h=0$, their Taylor expansions then contain only even powers of $h$. This is the mechanism that makes centered differences second-order accurate. Indeed, the centered difference $h^{-1}(f(x+\frac h2)-f(x-\frac h2))$ does not change when $h$ is replaced by $-h$, whereas the forward difference turns into the backward difference, and has a term of first order.

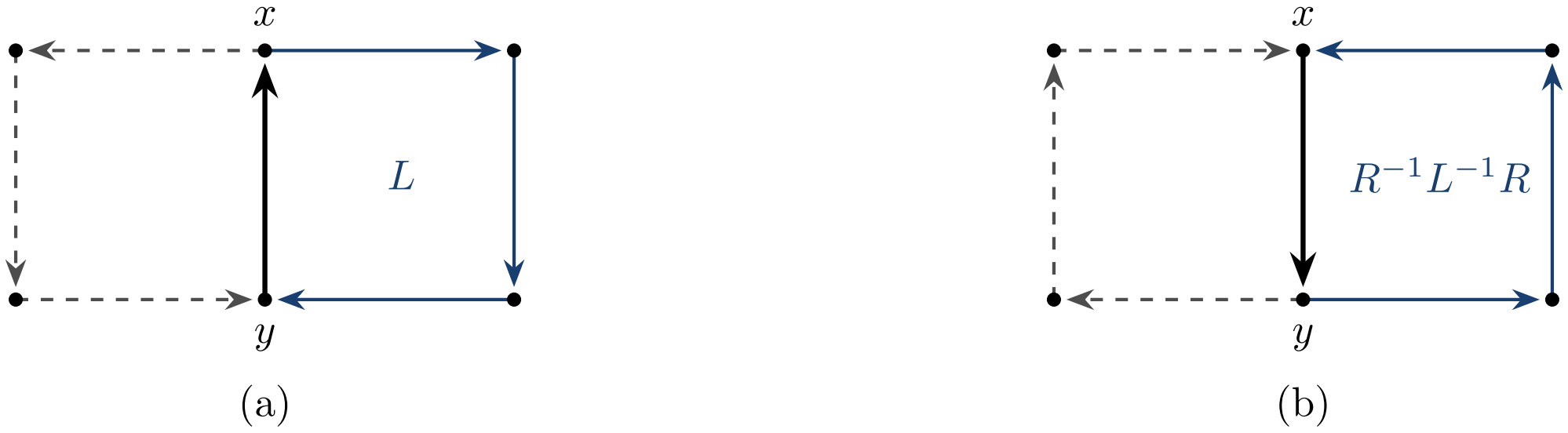
\begin{figure}[htbp]
\centering
\begin{minipage}[c]{0.47\linewidth}
\centering
\begin{tikzpicture}[>=Stealth,thick,font=\small]
 \coordinate (a) at (0,0); \coordinate (b) at (0,2.1);
 \coordinate (c) at (2.1,2.1); \coordinate (d) at (2.1,0);
 \coordinate (p) at (-2.1,0); \coordinate (q) at (-2.1,2.1);
 \draw[linkblue,->,shorten >=3pt] (b)--(c); \draw[linkblue,->,shorten >=3pt] (c)--(d); \draw[linkblue,->,shorten >=3pt] (d)--(a);
 \draw[black!70,dashed,->,shorten >=3pt] (b)--(q); \draw[black!70,dashed,->,shorten >=3pt] (q)--(p); \draw[black!70,dashed,->,shorten >=3pt] (p)--(a);
 \draw[black,very thick,->,shorten >=3pt] (a)--(b);
 \foreach \p in {a,b,c,d,p,q}{\fill[black] (\p) circle (1.7pt);}
 \node[below=2pt] at (a) {$y$}; \node[above=2pt] at (b) {$x$};
 \node[text=linkblue] at (1.15,1.05) {$L$};
\end{tikzpicture}

\small (a)
\end{minipage}\hfill
\begin{minipage}[c]{0.47\linewidth}
\centering
\begin{tikzpicture}[>=Stealth,thick,font=\small]
 \coordinate (a) at (0,0); \coordinate (b) at (0,2.1);
 \coordinate (c) at (2.1,2.1); \coordinate (d) at (2.1,0);
 \coordinate (p) at (-2.1,0); \coordinate (q) at (-2.1,2.1);
 \draw[linkblue,->,shorten >=3pt] (a)--(d); \draw[linkblue,->,shorten >=3pt] (d)--(c); \draw[linkblue,->,shorten >=3pt] (c)--(b);
 \draw[black!70,dashed,->,shorten >=3pt] (a)--(p); \draw[black!70,dashed,->,shorten >=3pt] (p)--(q); \draw[black!70,dashed,->,shorten >=3pt] (q)--(b);
 \draw[black,very thick,->,shorten >=3pt] (b)--(a);
 \foreach \p in {a,b,c,d,p,q}{\fill[black] (\p) circle (1.7pt);}
 \node[below=2pt] at (a) {$y$}; \node[above=2pt] at (b) {$x$};
 \node[text=linkblue] at (1.15,1.05) {$R^{-1}L^{-1}R$};
\end{tikzpicture}

\small (b)
\end{minipage}
\caption{Replacing $h$ by $-h$ with the midpoint of the link fixed. (a) The loops adjacent to the link for $h$, starting at $y$. (b) The same loops for $-h$, traversed backwards and starting at $x$.}
\label{fig:reversal}
\end{figure}

For the average of $J_i$ along the link the symmetry is clear, since the interval of integration is centered at the midpoint. For the lattice force it can be seen as follows. If we replace $h$ by $-h$ and keep the midpoint fixed, the endpoints of the link are interchanged. The plaquettes adjacent to the link remain the same, but the loops around them are traversed backwards, as shown in \cref{fig:reversal}. For $G=U(1)$ this inverts the holonomies, so their projections change sign. The force is $h^{-3}$ times the sum of these projections, and $h^{-3}$ changes sign as well, so the force remains the same. For general $G$ the starting point of the loops matters too, and this is taken into account by the transport to the midpoint. The same symmetry will be used for the action and the interpolated connection in \cref{sec:observables}, and it is the reason why the expansions in \cref{sec:expansion} contain only even powers.

\begin{proposition}[Force consistency]
\label{prop:source-consistency}
For any smooth connection $B$, we have
\begin{equation}
 \mathcal J_h(B)=A_{B,h}J+h^2\cR_h(B),
 \label{eq:source-consistency}
\end{equation}
where $\cR_h$ is smooth jointly in signed $h$, the base point and smooth family parameters.
\end{proposition}

\begin{proof}
For $j\ne i$, put $R_j=U_B(x-he_j,x)$ and write $P_{ij}(h,x)$ for the plaquette holonomy. The two loops in \cref{fig:plaquette-staples}(b), starting with the directed link from $x$ to $x+he_i$, have holonomies
\begin{equation}
 L^+_{h,ij}(x)=P_{ij}(h,x),\qquad
 L^-_{h,ij}(x)=R_j^{-1}P_{ij}(h,x-he_j)^{-1}R_j.
\end{equation}
The second expression reverses the orientation of the plaquette based at $x-he_j$ and changes its base point to $x$. Expanding the backward covariant difference in \eqref{eq:based-force} gives
\begin{equation}
\begin{aligned}
 \mathcal J_{h,i}(B;x)&=h^{-3}\sum_{j\ne i}\bigl(\pi(P_{ij}(h,x))-\Ad_{R_j^{-1}}\pi(P_{ij}(h,x-he_j))\bigr)\\
 &=h^{-3}\sum_{j\ne i}\bigl(\pi(L^+_{h,ij}(x))+\pi(L^-_{h,ij}(x))\bigr).
\end{aligned}
\end{equation}
Here we used the equivariance of $\pi$ and the identity $\pi(P^{-1})=-\pi(P)$.

Let $y=x-he_i$ and $R=U_B(y,x)$. Each of the adjacent loops for step $h$ starting at $y$ has holonomy $L=RS$, where $S$ is the transport along the remaining three links. For step $-h$, starting at $x$, the corresponding loop has the reversed orientation and holonomy $R^{-1}S^{-1}=R^{-1}L^{-1}R$. The two loops in each coordinate plane are paired in this way (see \cref{fig:reversal}). Since $\pi(R^{-1}L^{-1}R)=-\Ad_{R^{-1}}\pi(L)$ and $(-h)^{-3}=-h^{-3}$, the signs cancel and we obtain
\begin{equation}
 \mathcal J_{-h,i}=\mathcal T_{B,i}(-h)\mathcal J_{h,i}.
 \label{eq:force-parity}
\end{equation}
By smoothness this identity holds also at $h=0$.

For the force transported to the midpoint we write
\begin{equation}
 \bar{\mathcal J}_{h,i}(B)=\mathcal T_{B,i}(-h/2)\mathcal J_{h,i}(B).
 \label{eq:midpoint-force}
\end{equation}
By \eqref{eq:force-parity} and the group property of the covariant translations, we have
\begin{equation}
 \bar{\mathcal J}_{-h,i}(B)=\mathcal T_{B,i}(h/2)\mathcal T_{B,i}(-h)\mathcal J_{h,i}(B)=\bar{\mathcal J}_{h,i}(B).
\end{equation}
For the centered covariant average we use the notation
\begin{equation}
 (\bar A_{B,h}v)_i=\mathcal T_{B,i}(-h/2)(A_{B,h}v)_i
 =\int_{-1/2}^{1/2}\mathcal T_{B,i}(\theta h)v_i\,\dd\theta.
 \label{eq:centered-average}
\end{equation}
The centered sample $\bar A_{B,h}J$ is even as well, by symmetry of the integration interval. Both fields are smooth through zero and equal $J$ there. Their difference $r_h=\bar{\mathcal J}_h(B)-\bar A_{B,h}J$ is even and vanishes at zero, so $r'_0=0$ and Taylor's formula gives
\begin{equation}
 r_h=h^2\int_0^1(1-\theta)r''_{\theta h}\,\dd\theta,
 \label{eq:midpoint-difference}
\end{equation}
where primes denote derivatives with respect to the mesh size. The integral is smooth jointly in the relevant variables. Transporting the difference back to the source gives \eqref{eq:source-consistency}.
\end{proof}

The midpoint frame is essential in this argument. At the source of the link, both $\mathcal J_{h,i}(B)$ and $(A_{B,h}J)_i$ have the first-order term $\frac h2D_iJ_i$. Thus in general neither of them is even in $h$, and the first-order terms cancel only in the difference.

\subsection{Truncation error}
\label{sec:sobolev}

We now convert \cref{prop:source-consistency} into an estimate of the residual in the discrete Sobolev norms. A smooth periodic function $v$ gives rise to a family
of lattice fields $u_h(n)=v(hn)$ as the mesh size
varies. We also consider samples on shifted lattices,
and more generally allow the function being sampled
to depend on the mesh size:
\(u_h(n)=v_h(hn+h\xi)\),
where $\xi\in\R^d$ is fixed. We call the family $v_h$
{\em uniformly smooth} if it is bounded independently of
$h$ in every fixed $C^m$ norm. Here derivatives are
taken with respect to the base point and any
additional parameters, including time but excluding
the mesh size. In particular, a smooth family
extending through $h=0$ is uniformly smooth on
compact parameter sets.

For example, by \eqref{eq:source-consistency}, the
force consistency residual is sampled from
$h^2\cR_h(B)$, where $\cR_h(B)$ is uniformly smooth.
We write $v_h=O_{C^\infty}(h^p)$ if
$|h|^{-p}v_h$ is uniformly smooth for $h\ne0$.

To measure lattice fields we use the discrete Sobolev norms \eqref{eq:discrete-sobolev-norm}. 
The normalized Fourier coefficients of $u$ are
\begin{equation}
 \tilde u(m)=h^d\sum_{n\in\Lambda_h}u(n)e^{-2\pi im\cdot hn},\qquad m\in(\mathbb Z/N\mathbb Z)^d.
 \label{eq:fourier-coefficients}
\end{equation}
Since the flat Laplacian \eqref{eq:hodge-identity-operator} has symbol $\lambda_h(m)=4h^{-2}\sum_j\sin^2(\pi m_j/N)$, these norms are given by
\begin{equation}
 \norm{u}_{H_h^k}^2=\sum_m(1+\lambda_h(m))^k|\tilde u(m)|^2,\qquad k\in\R,
 \label{eq:Hh-norm}
\end{equation}
by Parseval's identity. These norms apply componentwise to arbitrary finite-dimensional coefficient spaces. We write $L_h^2=H_h^0$. Uniform smoothness of a sampled family controls all of them.

\begin{lemma}[Sampling estimate]
\label{lem:sampling}
Let $u_h(n)=v_h(hn+h\xi)$ with $v_h=O_{C^\infty}(h^p)$. 
Then we have $\norm{u_h}_{H_h^k}\le C_k|h|^p$ for every fixed $k\in\R$.
\end{lemma}

\begin{proof}
By homogeneity we may take $p=0$. Let $k$ be a nonnegative integer. The squared moduli of the symbols of $\pa_{1,h}^+,\ldots,\pa_{d,h}^+$ add up to $\lambda_h(m)$. By the multinomial theorem, we obtain
\begin{equation}
 \norm{u}_{H_h^k}^2=\sum_{|\alpha|\le k}\frac{k!}{\alpha!\,(k-|\alpha|)!}\norm{\pa_h^\alpha u}_{L_h^2}^2,
 \qquad \pa_h^\alpha=(\pa_{1,h}^+)^{\alpha_1}\cdots(\pa_{d,h}^+)^{\alpha_d}.
\end{equation}
By the fundamental theorem of calculus we have $\pa_{j,h}^+v_h(x)=\int_0^1\pa_jv_h(x+\theta he_j)\,\dd\theta$, so the difference quotient is the average of the derivative over a segment of length $h$. Iterating this, we see that $\pa_h^\alpha u_h$ is bounded by the maximum of $|\pa^\alpha v_h|$. This proves the claim for integral $k\ge0$, since the weights $h^d$ of the lattice points add up to one. The remaining indices follow, because the norms are nondecreasing in $k$.
\end{proof}

For a continuously differentiable reference $\bar U_h=e^{hc_h}$, we define its residual in the normalized tangent frame by
\begin{equation}
 R_h=h^{-1}\dot{\bar U}_h\bar U_h^{-1}+J_h^W(\bar U_h).
 \label{eq:reference-residual}
\end{equation}
For the exact reference $c_{h,i}=h^{-1}\Log U_B(x,x+he_i)$, smooth division by $h$ gives a smooth extension through $h=0$ with value $B_i(x)$. Thus $c_h(t)$ is bounded uniformly in every $H_h^k$. The residual of the exact reference is estimated as follows.

\begin{theorem}[Second-order consistency]
\label{thm:second-order-consistency}
Let $B$ be a smooth solution of \eqref{eq:YM-flow} on $[0,T]$ and let $\bar U_h=\mathcal A_h(B)$. Then for every fixed $k\in\R$, we have
\begin{equation}
 \sup_{0\le t\le T}\norm{R_h(t)}_{H_h^k}\le C_kh^2.
 \label{eq:residual-h2}
\end{equation}
More precisely, $h^{-2}R_h$ is sampled from a uniformly smooth family.
\end{theorem}

\begin{proof}
By \eqref{eq:holonomy-variation}, the heat equation $\dot B=-J$ and \eqref{eq:source-consistency}, the residual is sampled from $h^2\cR_h(B(t))$. Since $\cR_h(B(t))$ is uniformly smooth, \cref{lem:sampling} gives \eqref{eq:residual-h2}.
\end{proof}

\section{Semilinear form of the logarithmic equation}
\label{sec:structure}

Consider the semilinear heat equation $\dot u=-\Delta u+N(u;t)$, where $\Delta$ is the nonnegative Laplacian. For stability in $H^r$, it suffices to have a Lipschitz estimate for $N$ from bounded sets in $H^r$ to $H^{r-1}$. The loss of one derivative can be absorbed by the dissipation, which controls the $H^{r+1}$ norm in the energy estimate. Here we establish a corresponding decomposition of the logarithmic Wilson--DeTurck field \eqref{eq:b-flow}, with bounds independent of the mesh size. The expansions of the curvature and the force, together with their estimates, are also used in \cref{sec:prescribed-gauge} for the Wilson flow itself. Unlike in the consistency analysis, we work with arbitrary lattice fields in bounded discrete Sobolev balls.

For $W=e^{hb}$, the plaquette product is
\begin{equation}
 P_{ij}=e^{hb_i}e^{hT_i b_j}e^{-hT_j b_i}e^{-hb_j}.
\end{equation}
Expanding the four exponentials and multiplying, we obtain
\begin{equation}
 P_{ij}=I+h^2(d_0b)_{ij}+h^2\tilde Q_h(b)_{ij},
 \label{eq:plaquette-expansion}
\end{equation}
since the terms of first degree in the exponents sum to \(h\bigl((T_i-I)b_j-(T_j-I)b_i\bigr)=h^2(d_0b)_{ij}\). As $\pi(I)=0$ and $d_0b$ is $\g$-valued, \eqref{eq:projected-curvature} gives
\begin{equation}
 F_{W,h}=d_0b+Q_h(b),\qquad Q_h=\pi(\tilde Q_h).
 \label{eq:projected-curvature-expansion}
\end{equation}
Writing $(X_1,X_2,X_3,X_4)=(b_i,T_i b_j,-T_j b_i,-b_j)$ for $i<j$, we have
\begin{equation}
 \tilde Q_h(b)_{ij}=\sum_{k_1+\cdots+k_4\ge2}\frac{h^{k_1+\cdots+k_4-2}}{k_1!\cdots k_4!}X_1^{k_1}\cdots X_4^{k_4}.
 \label{eq:Q-series}
\end{equation}
We call expressions of this type, consisting of products of shifted fields and analytic functions of their scaled values, terms of order zero.

Next we compare the covariant differences with the flat ones. Write
\begin{equation}
 d_{W,h}=d_0+M_b,\qquad \delta_{W,h}=\delta_0+K_b.
 \label{eq:covariant-corrections}
\end{equation}
The corrections are sums of shifts and pointwise operators with order-zero coefficients. For example, using $\Ad_{e^X}=e^{\ad_X}$, we have
\begin{equation}
 \nabla_{W,j}^+-\pa_{j,h}^+=\ad_{b_j}\varphi(h\ad_{b_j})T_j,\qquad \varphi(Z)=\int_0^1 e^{\theta Z}\,\dd\theta,
\end{equation}
where $\varphi$ is the analytic extension of $(e^Z-I)/Z$. In particular, the factor $h^{-1}$ in the difference has disappeared. The operator preceding $T_j$ acts pointwise on the field. Taking adjoints gives the corresponding backward correction. Then by \eqref{eq:covariant-force}, we have
\begin{equation}
 J_h^W(W)=\delta_0d_0b+N_h^1(b),\qquad N_h^1=\delta_0Q_h+K_b(d_0b+Q_h),
 \label{eq:force-structure}
\end{equation}
and the gauge term is
\begin{equation}
 d_{W,h}\delta_0(b-c)=d_0\delta_0(b-c)+N_h^2(b;t),\qquad N_h^2=M_b\delta_0(b-c).
 \label{eq:gauge-structure}
\end{equation}
By the flat Hodge identity \eqref{eq:hodge-identity-operator}, the modified equation is thus
\begin{equation}
 \dexp_{hb}\dot b=-\Delta_hb+d_0\delta_0c-N_h^1-N_h^2.
\end{equation}
The inverse exponential differential has the expansion $\dexp_{hb}^{-1}=I+hK_{\exp}(b)$, with $K_{\exp}$ an analytic order-zero coefficient. Hence, with
\begin{equation}
 N_h=-N_h^1-N_h^2+hK_{\exp}(b)(-\Delta_hb+d_0\delta_0c-N_h^1-N_h^2),
 \label{eq:remainder-formula}
\end{equation}
the Wilson--DeTurck field admits the decomposition
\begin{equation}
 \mathcal V_h(b;t)=-\Delta_hb+d_0\delta_0c(t)+N_h(b;t).
 \label{eq:structure-theorem}
\end{equation}
The remainder loses at most one derivative, uniformly in the mesh size.

\begin{theorem}[Uniform estimates for the remainder]
\label{thm:structure-wilson}
For every $r>d/2$ and $M>0$, there exist $h_0>0$ and $C_M>0$ such that
\begin{equation}
 \norm{N_h(b;t)}_{H_h^{r-1}}\le C_M,\qquad
 \norm{N_h(b;t)-N_h(b';t)}_{H_h^{r-1}}\le C_M\norm{b-b'}_{H_h^r}
 \label{eq:wilson-structure-lipschitz}
\end{equation}
whenever $0<h<h_0$ and the $H_h^r$ norms of $b,b'$ and $c(t)$ are bounded by $M$. On the same sets, $\tilde Q_h$ and $Q_h$ are bounded and Lipschitz in $H_h^r$.
\end{theorem}

\begin{proof}
Let $C_r$ be the algebra constant in \eqref{eq:algebra-embedding}. In \eqref{eq:Q-series}, the sum of the absolute coefficients of the products of degree $k$ is bounded by $h^{k-2}4^k/k!$. By the algebra estimate and the isometry of shifts, the terms of degree $k$ together have $H_h^r$ norm bounded by \({4^k}h^{k-2}C_r^{k-1}M^k/{k!}\). By telescoping the products, we obtain a bound for their difference at $b$ and $b'$ by replacing $M^k$ with $kM^{k-1}\norm{b-b'}_{H_h^r}$. Both bounds are summable over $k\ge2$ uniformly for $h\le1$. Thus $\tilde Q_h$ and $Q_h$ are bounded and Lipschitz in $H_h^r$.

The same argument applies to the coefficients of $M_b,K_b$ and $K_{\exp}(b)$, taking $h$ sufficiently small for the locally analytic series. By the product estimates, these operators are bounded and Lipschitz in the operator norms on $H_h^r$ and $H_h^{r-1}$. Applying the difference estimates in \eqref{eq:flat-estimates} to the decompositions \eqref{eq:force-structure} and \eqref{eq:gauge-structure}, we obtain the boundedness and Lipschitz estimates for $N_h^1$ and $N_h^2$ from $H_h^r$ to $H_h^{r-1}$.

Finally, the factor $h$ in $h\Delta_h$ and $hd_0\delta_0$ cancels the normalization of one of the differences, so these operators are uniformly bounded from $H_h^r$ to $H_h^{r-1}$. The formula \eqref{eq:remainder-formula} and the operator estimates for $K_{\exp}(b)$ now give \eqref{eq:wilson-structure-lipschitz}.
\end{proof}

\section{Stability and convergence}
\label{sec:convergence}

Our aim is to estimate the dependence of the solution on the initial data and on perturbations of the evolution equation. In particular, an approximate solution can be regarded as an exact solution of an equation with an additional forcing term, namely its residual. A Lipschitz estimate with respect to the initial data and the forcing then allows us to transfer the order of consistency to the order of convergence. We prove such an estimate first for the modified flow, and then for the Wilson flow itself.

\subsection{Stability of the modified flow}
\label{sec:modified-stability}

In the modified equation \eqref{eq:b-flow} the dissipation acts on the whole error, and the semilinear structure established in \cref{sec:structure} allows us to use the usual parabolic energy estimates and Gronwall's inequality. We state the result for a general reference, whose residual $R_h$ is defined by \eqref{eq:reference-residual}.

\begin{theorem}[Stability of the modified flow]
\label{thm:stability}
Let $r>d/2$ and $M>0$, and let $c_h(t)$ and $b_h^0$ be $\g$-valued link fields, with $c_h$ continuously differentiable on $[0,T]$ and $\sup_t\norm{c_h(t)}_{H_h^r}\le M$. Set
\begin{equation}
 \kappa_h=\norm{b_h^0-c_h(0)}_{H_h^r}+\norm{R_h}_{L^2(0,T;H_h^{r-1})}.
 \label{eq:stability-data}
\end{equation}
There are $h_0,\eta,C_T>0$, depending on $d,G,r,M,T$, such that if $0<h<h_0$ and $\kappa_h\le\eta$, the modified equation \eqref{eq:b-flow} with initial value $b_h^0$ has a unique solution $b_h$ on $[0,T]$ satisfying
\begin{equation}
 \sup_{0\le t\le T}\norm{b_h-c_h}_{H_h^r}+\norm{b_h-c_h}_{L^2(0,T;H_h^{r+1})}\le C_T\kappa_h.
 \label{eq:stability-estimate}
\end{equation}
\end{theorem}

\begin{proof}
By the uniform Sobolev embedding, 
whenever $h$ is sufficiently small,
the field $\mathcal V_h(b;t)$ is defined
and locally Lipschitz in $b$ on the $H_h^r$ ball
of radius $M+1$, and is continuous in $t$.
Since $\norm{b_h^0-c_h(0)}_{H_h^r}
\le \kappa_h$, the modified equation \eqref{eq:b-flow}
has a unique local solution for $\kappa_h<1$.
Write $e=b_h-c_h$. Since the gauge term vanishes at the reference, we have
$\dot c_h=\mathcal V_h(c_h;t)+\tau_h$ with $\tau_h=\dexp_{hc_h}^{-1}R_h$.
While $\norm{e}_{H_h^r}\le1$, we have
$\norm{b_h}_{H_h^r}\le M+1$. Subtracting the
reference equation from the modified equation
and using \eqref{eq:structure-theorem}, the terms
$d_0\delta_0c_h$ cancel and we obtain
\begin{equation}
 \dot e=-\Delta_he+f,\qquad
 f=N_h(c_h+e;t)-N_h(c_h;t)-\tau_h.
\end{equation}
By \cref{thm:structure-wilson}, the nonlinear
difference is bounded in $H_h^{r-1}$ by
$C\norm{e}_{H_h^r}$. 
Moreover, we have
$\norm{\tau_h}_{H_h^{r-1}}\le C\norm{R_h}_{H_h^{r-1}}$
by the mixed product estimate and the bounds on
$\dexp_{hc_h}^{-1}$. Using \eqref{eq:flat-estimates}
and Fourier duality, we obtain
\begin{equation}
 \begin{aligned}
 \frac12\frac{\dd}{\dd t}\norm{e}_{H_h^r}^2
 &= -\ip{\Delta_he}{e}_{H_h^r}+\ip{f}{e}_{H_h^r}
 \le -\norm{e}_{H_h^{r+1}}^2+\norm{e}_{H_h^r}^2
      +\norm{f}_{H_h^{r-1}}\norm{e}_{H_h^{r+1}}.
 \end{aligned}
\end{equation}
Young's inequality gives
\begin{equation}
 \frac{\dd}{\dd t}\norm{e}_{H_h^r}^2
   +\norm{e}_{H_h^{r+1}}^2
 \le C\norm{e}_{H_h^r}^2+C\norm{R_h}_{H_h^{r-1}}^2 .
 \label{eq:energy-inequality}
\end{equation}
Gronwall's inequality and integration give
\eqref{eq:stability-estimate} as long as
$\norm{e}_{H_h^r}\le1$. For $\kappa_h$ sufficiently
small, this estimate gives $\norm{e}_{H_h^r}\le1/2$.
Thus $b_h$ remains in the ball of radius $M+1/2$,
and by the ODE continuation theorem the solution
extends to $[0,T]$, with \eqref{eq:stability-estimate}
holding throughout this interval.
\end{proof}

Apart from the bound $M$, the only conditions concern the size of the initial error and of the residual. We will use this freedom with the exact sample in \cref{sec:convergence-proof} and with the corrected samples in \cref{sec:expansion}.

\subsection{Stability in the initial gauge}
\label{sec:prescribed-gauge}

The original Wilson equation is diffusive in the directions transverse to flat discrete gradients. 
Rather than supplying the missing diffusion by a gauge modification, we now estimate the longitudinal part of the nonlinear force directly. 
This gives a stability estimate for the Wilson flow itself, without loss of derivatives. The estimate holds in the gauge of the initial data, which we call the initial gauge.

On link fields we introduce the operators
\begin{equation}
 \Pi_h^{\lpar}=d_0\Delta_h^{-1}\delta_0,\qquad
 \Pi_h^{\perp}=I-\Pi_h^{\lpar},
\end{equation}
where the inverse acts on mean-zero site
fields. These are the flat orthogonal projections
onto discrete gradients and their orthogonal
complement, respectively. We call the two
components of a field longitudinal and transverse.
In Fourier variables,
$\Pi_h^{\lpar}$ is multiplication by the matrix
\begin{equation}
 \frac{\sigma(m)\sigma(m)^*}{|\sigma(m)|^2}\quad(m\ne0),\qquad
 \sigma_j(m)=h^{-1}\bigl(e^{2\pi i m_j/N}-1\bigr),
\end{equation}
and by zero for $m=0$, where $\sigma_j$ is the symbol
of $\pa_{j,h}^+$ and $|\sigma(m)|^2=\lambda_h(m)$.
Hence both projections commute with $\Delta_h$ and
are contractions in every $H_h^s$. Since $d_0^2=0$ and $\delta_0^2=0$, the Hodge identity \eqref{eq:hodge-identity-operator} gives
\begin{equation}
 \delta_0d_0=\Delta_h\Pi_h^\perp,\qquad
 d_0\Pi_h^{\lpar}=0,\qquad
 \Pi_h^{\lpar}\delta_0=0
\end{equation}
on fields of the respective degrees.

We now apply these identities to the projected curvature $F_b=F_{e^{hb},h}$ and the Wilson force $J_b=J_h^W(e^{hb})=\delta_{e^{hb},h}F_b$ of a lattice connection $e^{hb}$. 
Recall that $F_b$ is a plaquette field, and that $J_b$ is a link field. By \eqref{eq:projected-curvature-expansion} and \eqref{eq:covariant-corrections}, we have
\begin{equation}
 F_b=d_0b+Q_h(b),\qquad
 J_b=\delta_0F_b+K_bF_b,
 \label{eq:curvature-force}
\end{equation}
where $Q_h(b)$ and $K_b$ involve no differences of $b$. The linear part of the curvature is $d_0b=d_0\Pi_h^\perp b$, so it depends only on the transverse component of $b$. 
Since $\Pi_h^{\lpar}\delta_0=0$, the longitudinal part of $J_b$ is
\begin{equation}
 \Pi_h^{\lpar} J_b=\Pi_h^{\lpar} K_bF_b.
\end{equation}
The term $\delta_0F_b$, which contains the second differences of $b$, has disappeared because $\delta_0^2=0$. The remaining term contains only first differences, which come from the linear part $d_0\Pi_h^\perp b$ of $F_b$. Thus $\Pi_h^{\lpar}J_b$ involves one derivative of the transverse component of $b$, and no derivatives of the longitudinal component. The next lemma is the corresponding estimate. For a fixed index $r$ we write $\abs{v}_s=\norm{v}_{H_h^{r+s}}$, so that $s$ counts the derivatives relative to $r$.

\begin{lemma}[Longitudinal force estimate]
\label{lem:longitudinal-force}
Let $r>d/2$, and let $b,c$ be $\g$-valued link
fields with $H_h^r$ norms bounded by $M$.
For sufficiently small $h$, let $J_b$ be as in \eqref{eq:curvature-force}, write
$\psi_b=\dexp_{hb}^{-1}=I+hK_{\exp}(b)$,
and define $J_c$ and $\psi_c$ analogously. The logarithmic
Wilson field has the decomposition
\begin{equation}
 \mathcal V_h^W(b)=-\psi_bJ_b
    =-\Delta_h\Pi_h^{\perp}b+N^W(b),
\end{equation}
where $N^W$ is bounded and Lipschitz from
the $H_h^r$ ball to $H_h^{r-1}$, uniformly
in $h$. With $e=b-c$ we have the estimates
\begin{equation}
\begin{aligned}
 \abs{J_b-J_c}_{-1}&\le C_M\bigl(\abs{e}_0+\abs{\Pi_h^{\perp}e}_1\bigr),\\
 \abs{\Pi_h^{\lpar}(\mathcal V_h^W(b)-\mathcal V_h^W(c))}_0
 &\le C_M\bigl((1+\abs{\Pi_h^{\perp}c}_1)\abs{e}_0+\abs{\Pi_h^{\perp}e}_1\bigr).
\end{aligned}
 \label{eq:longitudinal-force}
\end{equation}
\end{lemma}

\begin{proof}
We use the expressions \eqref{eq:curvature-force} for $F_b$ and $J_b$, and similarly for $c$.
Since $Q_h$ is bounded and Lipschitz in $H_h^r$,
we have $\abs{F_c}_0\le C_M(1+\abs{\Pi_h^\perp c}_1)$ and
$\abs{F_b-F_c}_0\le C_M(\abs{e}_0+\abs{\Pi_h^\perp e}_1)$.
The first force difference estimate follows
from \eqref{eq:force-structure}, since its
remainder is Lipschitz from $H_h^r$ to
$H_h^{r-1}$. The longitudinal part of $J_b-J_c$ is $\Pi_h^{\lpar}(K_bF_b-K_cF_c)$.
Expanding this difference and using the
operator estimates on $H_h^r$ gives
\begin{equation}
 \abs{\Pi_h^{\lpar}(J_b-J_c)}_0
 \le C_M\bigl((1+\abs{\Pi_h^{\perp}c}_1)\abs{e}_0+\abs{\Pi_h^{\perp}e}_1\bigr).
\end{equation}
Since $\abs{J_c}_{-1}\le C_M(1+\abs{\Pi_h^\perp c}_1)$,
the inverse estimate
$\abs{hv}_0\le C\abs{v}_{-1}$
and the operator estimates for $K_{\exp}$
give the same bound for
$h(K_{\exp}(b)J_b-K_{\exp}(c)J_c)$ in $H_h^r$.
This proves the projected estimate for
$\mathcal V_h^W$. Its decomposition and the
bounds on $N^W$ follow from
\eqref{eq:force-structure} and the same inverse
estimate, as in the proof of \cref{thm:structure-wilson}.
\end{proof}

An energy argument is still possible, although there is no diffusion in the longitudinal equation.
The nonlinear terms lose one derivative. In the transverse equation this loss is compensated by the dissipation, as in \cref{thm:stability}.
In the longitudinal equation, by \cref{lem:longitudinal-force}, the lost derivative falls only on transverse components,
so it is controlled by the dissipation in the transverse equation. The residual has to be treated separately.
Its transverse part may be one derivative below the error, and we measure it in $L^2(0,T;H_h^{r-1})$ as before.
A loss of derivatives in its longitudinal part would not be compensated, so we measure this part in the same norm $H_h^r$ as the error.
It is then paired with the error directly, and it suffices that this norm be integrable in time.

\begin{theorem}[Stability in the initial gauge]
\label{thm:prescribed-stability}
Let $r>d/2$, let $c_h(t)$ be a continuously
differentiable $\g$-valued link field on $[0,T]$
with $\sup_t\norm{c_h(t)}_{H_h^r}\le M$, and let
$V_h$ be the Wilson flow with
$V_h(0)=e^{hb_h^0}$ for a $\g$-valued link field
$b_h^0$. With $R_h$ as in
\eqref{eq:reference-residual}, put
\begin{equation}
 \begin{aligned}
 \hat\kappa_h={}&\norm{b_h^0-c_h(0)}_{H_h^r}
 +\norm{\Pi_h^\perp R_h}_{L^2(0,T;H_h^{r-1})}
 +\norm{\Pi_h^{\lpar} R_h}_{L^1(0,T;H_h^r)}.
 \end{aligned}
\end{equation}
There are $h_0,\eta,C_T>0$, depending only on
$d,G,r,M,T$, such that if $0<h<h_0$ and
$\hat\kappa_h\le\eta$, the normalized logarithm
$p_h=h^{-1}\Log V_h$ is defined on $[0,T]$ and
satisfies
\begin{equation}
 \sup_{0\le t\le T}\norm{p_h-c_h}_{H_h^r}
 +\norm{\Pi_h^{\perp}(p_h-c_h)}_{L^2(0,T;H_h^{r+1})}
 \le C_T \hat\kappa_h.
 \label{eq:initial-gauge-stability}
\end{equation}
\end{theorem}

\begin{proof}
We suppress the mesh and time indices, and write
$P=\Pi_h^{\lpar}$ and $\Pi=\Pi_h^\perp$.
Since $\abs{b_h^0}_0\le M+\eta$, the uniform embedding gives
$\norm{hb_h^0}_{\ell^\infty}\le Ch(M+\eta)$. Hence for small $h$
the logarithm of $V_h(0)$ is defined, and $p(0)=b_h^0$.
The reference equation is
$\dot c=\mathcal V_h^W(c)+\psi_c R_h$.
Split the residual into $R_\perp=\Pi R_h$ and
$R_{\lpar}=PR_h$. Recall that $\psi_c=I+hK_{\exp}(c)$.
Since $PR_\perp=0$, we have $P\psi_cR_\perp=hPK_{\exp}(c)R_\perp$, and
the factor $h$ compensates for one derivative by the inverse
estimate. With the operator estimates for $K_{\exp}(c)$ this gives
\begin{equation}
 \begin{aligned}
 \abs{\psi_c R_\perp}_{-1}+\abs{P\psi_c R_\perp}_0
 &\le C_M\abs{R_\perp}_{-1},\\
 \abs{\psi_c R_{\lpar}}_0
 &\le C_M\abs{R_{\lpar}}_0.
 \end{aligned}
\end{equation}

The estimate in \cref{lem:longitudinal-force} involves $\abs{\Pi c}_1$,
which is not bounded in terms of $M$. We first estimate it in $L^2$ in time. We pair the transverse reference
equation
\begin{equation}
 \Pi\dot c=-\Delta_h\Pi c+
          \Pi(N^W(c)+\psi_c R_h)
\end{equation}
with $\Pi c$ in $H_h^r$. By
\eqref{eq:flat-estimates}, the bounds
on $c$ and $N^W(c)$,
and Young's inequality, we have
\begin{equation}
 \int_0^T\abs{\Pi c}_1^2\,\dd t
 \le C_{M,T}\bigl(1+
       \norm{R_\perp}_{L^2 H_h^{r-1}}^2+
       \norm{R_{\lpar}}_{L^1 H_h^r}\bigr).
\end{equation}
In this estimate the transverse residual is
paired by duality and $\psi_c R_{\lpar}$
is paired directly in $H_h^r$.

Let $e=p-c$. While the logarithm
is defined and $\abs{e}_0\le1$, we have
$\abs{p}_0\le M+1$, and the error satisfies the equation
\begin{equation}
 \dot e=\mathcal V_h^W(p)-\mathcal V_h^W(c)
                  -\psi_c R_h.
\end{equation}
We pair the transverse equation in $H_h^r$ using
the Lipschitz estimate for $N^W$ and Sobolev
duality. In the longitudinal equation we use
\cref{lem:longitudinal-force}. This gives
\begin{equation}
 \begin{aligned}
 \frac{\dd}{\dd t}\abs{\Pi e}_0^2+\abs{\Pi e}_1^2
 &\le C_M\bigl(\abs{e}_0^2+\abs{R_\perp}_{-1}^2+\abs{e}_0\abs{R_{\lpar}}_0\bigr),\\
 \frac{\dd}{\dd t}\abs{Pe}_0^2
 &\le C_M\abs{e}_0\bigl((1+\abs{\Pi c}_1)\abs{e}_0+\abs{\Pi e}_1
      +\abs{R_\perp}_{-1}+\abs{R_{\lpar}}_0\bigr).
 \end{aligned}
\end{equation}
Adding these estimates and using Young's inequality, we obtain
\begin{equation}
 \frac{\dd}{\dd t}\abs{e}_0^2+\frac12\abs{\Pi e}_1^2
 \le C_M\bigl((1+\abs{\Pi c}_1^2)\abs{e}_0^2+\abs{R_\perp}_{-1}^2+\abs{e}_0\abs{R_{\lpar}}_0\bigr).
\end{equation}
We multiply by the integrating factor for
$C_M(1+\abs{\Pi c}_1^2)$ and integrate from $0$ to $t$, as long as
the logarithm is defined and $\abs{e}_0\le1$ on this interval. The bound on $\int_0^T\abs{\Pi c}_1^2\,\dd t$
makes the factor uniformly bounded away from
zero for small $\hat\kappa_h$. Taking the
supremum, we can absorb the last contribution
$C_T\sup_t\abs{e}_0\,\norm{R_{\lpar}}_{L^1H_h^r}$
by Young's inequality. This yields
\eqref{eq:initial-gauge-stability} as long as $\abs{e}_0\le1$.

For sufficiently small $\hat\kappa_h$ it
improves the error bound to $\abs{e}_0\le1/2$. The uniform
embedding gives $\norm{hp}_{\ell^\infty}\le
Ch(M+1)$, so the link variables remain strictly inside
the local logarithm chart for small $h$. The Wilson flow exists globally at
fixed $h$, and continuation gives
\eqref{eq:initial-gauge-stability} on $[0,T]$.
\end{proof}

\subsection{Convergence to the Yang--Mills heat flow}
\label{sec:convergence-proof}

We now take the reference to be the exact sample of a smooth Yang--Mills heat flow, whose residual is of order $h^2$ in every fixed discrete Sobolev norm. Since the Wilson flow is covariant under time-independent gauge transformations, it suffices that the initial lattice connection be close to the reference after a gauge transformation $g_h^0$. The initial gauge is then the one fixed by $g_h^0$.

\begin{theorem}[Convergence of the Wilson flow]
\label{thm:main}
Let $d\ge2$, $r>d/2$, and let $B\in C^\infty([0,T]\times\T^d;\g\otimes T^*\T^d)$ solve \eqref{eq:YM-flow}. Write $c_h=h^{-1}\Log\mathcal A_h(B)$. Let $V_h$ be a Wilson flow and suppose there is a gauge transformation $g_h^0$ and a $\g$-valued link field $b_h^0$ such that
\begin{equation}
 V_h(0)^{g_h^0}=e^{hb_h^0},\qquad \norm{b_h^0-c_h(0)}_{H_h^r}\le\eps_h,\qquad \eps_h\to0.
 \label{eq:initial-discrepancy}
\end{equation}
Then for sufficiently small $h$ the following hold.
\begin{enumerate}[label=\textup{(\alph*)}]
\item The normalized logarithm $p_h=h^{-1}\Log(V_h^{g_h^0})$ is defined on $[0,T]$, and
\begin{equation}
 \sup_{0\le t\le T}\norm{p_h-c_h}_{H_h^r}+\norm{\Pi_h^{\perp}(p_h-c_h)}_{L^2(0,T;H_h^{r+1})}\le C_T(\eps_h+h^2).
 \label{eq:main-original-gauge}
\end{equation}
\item The solution $b_h$ of \eqref{eq:b-flow} with initial value $b_h^0$ is defined on $[0,T]$. There is a time-dependent gauge transformation $g_h=g_h^0q_h$, with $q_h(0)=I$, for which $V_h^{g_h}=e^{hb_h}$ and
\begin{equation}
 \sup_{0\le t\le T}\norm{b_h-c_h}_{H_h^r}+\norm{b_h-c_h}_{L^2(0,T;H_h^{r+1})}\le C_T(\eps_h+h^2).
 \label{eq:main-field-estimate}
\end{equation}
\item For exact initial data $V_h(0)=\mathcal A_h(B(0))$ and $g_h^0=I$, we have for every fixed $s\in\R$ and sufficiently small $h$
\begin{equation}
 \sup_{0\le t\le T}\norm{p_h-c_h}_{H_h^s}+\norm{p_h-c_h}_{L^2(0,T;H_h^{s+1})}\le C_{T,s}h^2.
 \label{eq:main-exact}
\end{equation}
\end{enumerate}
The constants may depend on the continuum solution and the Sobolev indices, but not on $h$ and $g_h^0$.
\end{theorem}

\begin{proof}
The exact reference is bounded uniformly in every fixed discrete Sobolev norm, and \cref{thm:second-order-consistency} gives $\kappa_h+\hat\kappa_h\le C_T(\eps_h+h^2)$. By time-independent gauge covariance, $V_h^{g_h^0}$ is a Wilson flow with initial value $e^{hb_h^0}$. Then \cref{thm:prescribed-stability} gives (a), and \cref{thm:stability} gives the estimate in (b). The gauge transformation $q_h$ is provided by \cref{prop:gauge-back} and the uniqueness of the Wilson flow.

For exact initial data we take $b_h^0=c_h(0)$. The initial error then vanishes in every Sobolev norm. Given $s\in\R$, we apply (a) with $\eps_h=0$ at a fixed index $r>d/2$ such that $r\ge s+1$. The supremum estimate at $s+1$ implies both bounds in \eqref{eq:main-exact}.
\end{proof}

The parts of the theorem differ in the dissipation they provide. In the initial gauge the additional derivative is controlled for the transverse part of the error, and after the gauge transformation $q_h$ it is controlled for the whole error.

By \eqref{eq:algebra-embedding} and \eqref{eq:main-exact} with $s>d/2$, we have $\norm{p_h-c_h}_{\ell^\infty}\le Ch^2$. For skew-Hermitian matrices $X$ and $Y$, the identity
\begin{equation}
 e^{hX}-e^{hY}=h\int_0^1e^{(1-\theta)hX}(X-Y)e^{\theta hY}\,\dd\theta
 \label{eq:exp-difference}
\end{equation}
gives $\norm{e^{hX}-e^{hY}}_{\mathrm{HS}}\le h|X-Y|$. Hence the link variables of $V_h$ and $\bar U_h$ differ by $O(h^3)$, which completes the proof of \cref{thm:intro-main}.

In dimensions $2\le d\le4$ the heat flow with smooth initial data exists for all times \cite{Rade1992,Waldron2019}, so the convergence theorem applies on every finite time interval. The smoothness of $B$ up to $t=0$ follows from parabolic regularity for the DeTurck form of the equation with smooth initial data, since the gauge transformation back to \eqref{eq:YM-flow} solves an ordinary differential equation with smooth coefficients.

\begin{remark}[Necessity of the norms]
The projection $\Pi_h^\perp$ in \eqref{eq:main-original-gauge} is necessary. For even $N$ take a nonzero $Z\in\g$ and the pure gauge connection $I^g$ given by $g(n)=\exp\big(\eps_h h^{r+1}(-1)^{n_1}Z\big)$. This connection is stationary, since all its plaquette holonomies are the identity. Its normalized logarithm is a flat gradient with $H_h^r$ norm comparable to $\eps_h$ and $H_h^{r+1}$ norm comparable to $\eps_h/h$. With $B=0$ and $\eps_h=h^{1/2}$, the full $L^2H_h^{r+1}$ error in the initial gauge is therefore unbounded.

The norm of the longitudinal residual cannot be lowered either. For a real site field $\varphi$, the reference $c_h=t\,d_0\varphi\,Z$ is a pure gauge, and its residual is the longitudinal field $R_h=d_0\varphi\,Z$. The Wilson flow with $V_h(0)=I$ is constant, so at time $T$ the error is $-TR_h$. Hence no $H_h^s$ norm of $R_h$ with $s<r$ controls the error uniformly in $h$.
\end{remark}

\subsection{Comparison of the two flows}
\label{sec:gauge-comparison}

The solutions in parts (a) and (b) of \cref{thm:main} are related by the gauge transformation $q_h$. Since the gauge term vanishes at the reference, we expect $q_h$ to stay close to the identity when the solutions stay close to the reference. The time-integrated control of one additional derivative in \eqref{eq:main-field-estimate} allows us to estimate it, with one derivative more than the solutions themselves.

\begin{corollary}[Comparison of the two flows]
\label{cor:gauge-recovery}
Under the assumptions of \cref{thm:main}, for sufficiently small $h$ we have
\begin{equation}
 \sup_{0\le t\le T}\norm{q_h-I}_{H_h^{r+1}}\le C_T(\eps_h+h^2).
 \label{eq:gauge-estimate}
\end{equation}
\end{corollary}

\begin{proof}
Suppress the subscripts $h$, and write $V=V_h^{g_h^0}=e^{hp}$, $W=e^{hb}$ and $e=b-c$, so that $V^q=W$. By construction $q$ solves \eqref{eq:gauge-back-ode} with $\Theta=-\delta_0e$ on $[0,T]$, and $\norm{\Theta}_{H_h^r}\le\norm{e}_{H_h^{r+1}}$ by \eqref{eq:flat-estimates}, since $d_0\delta_0\le\Delta_h$. It follows from \eqref{eq:main-field-estimate} that $\int_0^T\norm{\Theta}_{H_h^r}\,\dd t\le C_T(\eps+h^2)$. For $\chi=q-I$ we have $\dot\chi=(I+\chi)\Theta$. The algebra estimate and Gronwall's inequality give $\sup_t\norm{\chi}_{H_h^r}\le C_T(\eps+h^2)$.

To gain a derivative, put $a_V=h^{-1}(V-I)$ and $a_W=h^{-1}(W-I)$. The identity on the links $V_iT_iq=qW_i$ gives
\begin{equation}
 \pa_{i,h}^+q=V_i^{-1}\big(q(a_{W,i}-a_{V,i})+[q-I,a_{V,i}]\big).
\end{equation}
The normalized exponential increment is bounded and Lipschitz on bounded $H_h^r$ sets. Thus the right-hand side has $H_h^r$ norm bounded by $C_M(\norm{b-p}_{H_h^r}+\norm{q-I}_{H_h^r})\le C_T(\eps+h^2)$, where $p$ is estimated by \eqref{eq:main-original-gauge}. The Fourier identity
\begin{equation}
 \norm{q-I}_{H_h^{r+1}}^2=\norm{q-I}_{H_h^r}^2+\sum_i\norm{\pa_{i,h}^+q}_{H_h^r}^2
\end{equation}
now gives \eqref{eq:gauge-estimate}.
\end{proof}

\subsection{Action, Wilson loops and interpolation}
\label{sec:observables}

\Cref{thm:main} is an error estimate of the type usual for finite differences, since it compares the lattice solution with the exact sample of the continuum solution. We now compare the lattice solution with the continuum solution itself, through the Wilson action, Wilson loops, and the smooth connection obtained by interpolation. The arguments are standard, and the estimates will be used for extrapolation in \cref{sec:expansion}.

We start with the action. By \eqref{eq:plaquette-expansion}, the action of $e^{hb}$ is half the squared $L_h^2$ norm of $d_0b+\tilde Q_h(b)$. Hence, for $b,b'$ in a fixed $H_h^r$ ball with $r>d/2$ and for small $h$, the reverse triangle inequality and \cref{thm:structure-wilson} give
\begin{equation}
 \abs[\big]{\sqrt{2S_h^W(e^{hb})}-\sqrt{2S_h^W(e^{hb'})}}
 \le\norm{d_0(b-b')}_{L_h^2}+\norm{\tilde Q_h(b)-\tilde Q_h(b')}_{L_h^2}\le C\norm{b-b'}_{H_h^r}.
 \label{eq:action-lipschitz}
\end{equation}
For transports along lattice paths, write $U_b=e^{hb}$. By \eqref{eq:exp-difference}, the link variables of $U_b$ and $U_{b'}$ differ by at most $h\norm{b-b'}_{\ell^\infty}$. Telescoping the product of unitary matrices, we obtain
\begin{equation}
 \norm{U_b(\gamma)-U_{b'}(\gamma)}_{\mathrm{HS}}
       \le \operatorname{length}(\gamma)\norm{b-b'}_{\ell^\infty}
 \label{eq:path-lipschitz}
\end{equation}
for every lattice path $\gamma$, where each traversed link contributes $h$ to the length. For a polygon that is fixed as $h\to0$, the length does not depend on $h$.

To approximate the connection on the whole torus, we regard the components of the logarithmic field as values at the link midpoints $x_{i,n}=hn+\frac h2e_i$, and interpolate them by trigonometric polynomials. For a $\g$-valued link field $b$ and $\mathcal B_N=\{-\lfloor N/2\rfloor,\ldots,\lceil N/2\rceil-1\}^d$ we set
\begin{align}
 \tilde b_i(m)&=h^d\sum_{n\in\Lambda_h}b_i(n)e^{-2\pi i m\cdot x_{i,n}},
\\
 (\mathcal I_{h,i}b_i)(x)&=\operatorname{Re}_{\g}\sum_{m\in\mathcal B_N}
         \tilde b_i(m)e^{2\pi i m\cdot x},
 \qquad \mathcal I_hb=\sum_i(\mathcal I_{h,i}b_i)\,\dd x^i,
 \label{eq:midpoint-trig-reconstruction}
\end{align}
where $\operatorname{Re}_{\g}$ is the coefficientwise real part in the complexification of $\g$. Then $\mathcal I_{h,i}b_i$ takes the values $b_i(n)$ at $x_{i,n}$. The coefficients $\tilde b_i(m)$ differ from those in \eqref{eq:fourier-coefficients} only by a phase. Since $1+\lambda_h(m)$ and $1+4\pi^2|m|^2$ are comparable on $\mathcal B_N$, Parseval's identity gives
\begin{equation}
 \norm{\mathcal I_hb}_{H^s(\T^d)}\le C_s\norm{b}_{H_h^s},\qquad s\in\R.
 \label{eq:trig-bound}
\end{equation}
For smooth functions, trigonometric interpolation converges faster than any power of $h$. More precisely, with $\varrho_{h,i}f(n)=f(x_{i,n})$ we have
\begin{equation}
 \norm{\mathcal I_{h,i}\varrho_{h,i}f-f}_{H^s}\le C_{s,p}h^p
 \label{eq:interpolation-error}
\end{equation}
for all $s\in\R$ and $p>0$, uniformly on bounded smooth families. Indeed, trigonometric polynomials with $|m_j|<N/2$ are reproduced exactly, so we can subtract a truncated Fourier series from $f$, and apply \eqref{eq:trig-bound} and \cref{lem:sampling} to the remainder.

Finally, we consider the exact samples. The normalized logarithm of the transport along a segment centered at $x$,
\begin{equation}
 \beta_h(B)_i(x)=h^{-1}\Log U_B(x-\tfrac h2e_i,x+\tfrac h2e_i),
 \label{eq:segment-logarithm}
\end{equation}
extends smoothly to $h=0$ with value $B_i(x)$. It is even in $h$, since changing the sign of $h$ inverts the transport. Similarly, the action density $h^{-4}w(P_{ij})$, centered at the plaquette midpoint, extends smoothly to $h=0$ with value $\frac12|(F_B)_{ij}|^2$. It is even as well, since changing the sign of $h$ moves the base point to the opposite corner of the same oriented square, and the holonomy is replaced by a conjugate. By Taylor's formula and periodic midpoint quadrature we get
\begin{equation}
 c_{h,i}(n)=B_i(x_{i,n})+h^2\rho_i(h,x_{i,n}),\qquad
 \abs{S_h^W(\mathcal A_h(B))-S(B)}\le Ch^2,
 \label{eq:action-consistency}
\end{equation}
where $\rho_i$ is smooth jointly in the mesh size, the midpoint and time.

\begin{corollary}[Action, Wilson loops and interpolated connection]
\label{cor:observables}
Under the assumptions of \cref{thm:main}, let $\gamma$ be a fixed closed coordinate polygon exactly represented on the lattices. Then we have the estimates
\begin{align}
 \sup_{0\le t\le T}\abs{S_h^W(V_h(t))-S(B(t))}&\le C_T(\eps_h+h^2),
 \label{eq:flowed-action-convergence}\\
 \sup_{0\le t\le T}\abs{\tr V_h(t)(\gamma)-\tr U_{B(t)}(\gamma)}&\le C_{T,\gamma}(\eps_h+h^2),
 \label{eq:wilson-loop-convergence}\\
 \sup_{0\le t\le T}\norm{\mathcal I_hb_h(t)-B(t)}_{H^r}+\norm{\mathcal I_hb_h-B}_{L^2(0,T;H^{r+1})}&\le C_T(\eps_h+h^2).
 \label{eq:reconstruction-error}
\end{align}
For exact initial data with $g_h^0=I$, the estimate \eqref{eq:reconstruction-error} holds for $\mathcal I_hp_h$ with every $s\in\R$ in place of $r$, and with right side $C_{T,s}h^2$.
\end{corollary}

\begin{proof}
By gauge invariance we can replace $V_h$ by $e^{hb_h}$ in the first two estimates. We compare $b_h$ with $c_h$ by \eqref{eq:main-field-estimate}, using \eqref{eq:action-lipschitz}, \eqref{eq:path-lipschitz} and \eqref{eq:trig-bound}, respectively. Then we compare the exact sample with $B$. For the action we use \eqref{eq:action-consistency}, and the transports along $\gamma$ agree exactly. For the interpolated connection we use the first part of \eqref{eq:action-consistency}, with \cref{lem:sampling} and \eqref{eq:trig-bound} for the remainder, and \eqref{eq:interpolation-error} with $f=B_i$. For exact initial data we use \eqref{eq:main-exact} instead of \eqref{eq:main-field-estimate}.
\end{proof}

\section{Even-order expansions and extrapolation}
\label{sec:expansion}

By \cref{thm:main}, the Wilson flow with exact initial data approximates the exact sample of the heat flow $B$ with an error of order $h^2$. In this section we show that the error has an expansion in even powers of $h$, with coefficients that are independent of $h$.

Let us explain the idea for the leading term. At the link midpoints the residual of $B$ in the Wilson equation is $h^2\mathcal E_2(B)$ up to terms of order $h^4$, where
\begin{equation}
 (\mathcal E_2(B))_j=-\tfrac1{12}\sum_i\big(D_i^3 F_{B,ij}+2[F_{B,ij},D_j F_{B,ij}]\big),\qquad D_i=\pa_i+\ad_{B_i},
 \label{eq:leading-covariant-defect}
\end{equation}
which is the expansion in \cite[\S3.3]{RamosSint2016}, rewritten by commuting covariant derivatives. Let $Z_2$ be the solution of the linearized heat equation
\begin{equation}
 \dot Z_2+DJ(B)[Z_2]=-\mathcal E_2(B),\qquad Z_2(0)=0.
 \label{eq:leading-correction}
\end{equation}
At $h=0$ the Wilson equation reduces to the heat equation, so replacing $B$ by $B+h^2Z_2$ changes the residual by $h^2(\dot Z_2+DJ(B)[Z_2])$, up to terms of order $h^4$. By \eqref{eq:leading-correction}, the residual of the corrected connection $B+h^2Z_2$ is therefore of order $h^4$. The stability theorems of \cref{sec:convergence} apply to any smooth reference, and bound its distance to the lattice solution by the initial error and the residual. Hence the Wilson flow started from the exact sample of $B(0)$ agrees with the exact sample of $B+h^2Z_2$ up to order $h^4$. In other words, $h^2Z_2$ is the leading error of the Wilson flow relative to the exact sample of $B$, in the normalized logarithms. It describes how the residual accumulates along the flow.

The Zeuthen flow \cite{RamosSint2016} removes the source of this error, since its residual has no term of order two. In this paper we keep the Wilson flow, and use the fact that $Z_2$ is independent of $h$. The error is then cancelled by combining the solutions on two meshes, and there is no need to compute $Z_2$.

The construction can be repeated to all orders. We will find smooth corrections $Z_4,Z_6,\ldots$ such that the residual of $B+h^2Z_2+\cdots+h^{2m-2}Z_{2m-2}$ is of order $h^{2m}$, and the lattice solution agrees with the exact sample of this connection up to the same order. This argument is classical. See \cite{Stetter1965} for discretizations of nonlinear equations in Banach spaces, and \cite{HairerLubich1984} for ordinary differential equations, where negative step sizes are used to obtain even powers.

\subsection{Corrected continuum connections}
\label{sec:corrected}

Let $B$ be a smooth heat flow on $[0,T]$. All the corrections solve the heat equation linearized at $B$, with different forcing terms. This equation is degenerate because of gauge invariance, but its initial value problem is still uniquely solvable.

\begin{lemma}[Linearized heat flow]
\label{lem:linearized-heat}
For smooth one-forms $z_0$ and $f$ on $\T^d$ and $[0,T]\times\T^d$, respectively, the equation
\begin{equation}
 \mathcal L_B z:=\dot z+DJ(B)[z]=f,\qquad z(0)=z_0
\end{equation}
has a unique smooth solution on $[0,T]\times\T^d$.
\end{lemma}

\begin{proof}
The operator $DJ(B)+d_B\delta_B$ has principal symbol $|\xi|^2 I$ and smooth coefficients. By linear parabolic theory on the torus, there is a smooth solution $w$ of
\begin{equation}
 \mathcal L_Bw+d_B\delta_Bw=f,\qquad w(0)=z_0.
\end{equation}
Then $z$ solves the original problem if and only if
\begin{equation}
 \mathcal L_B(z-w)=d_B\delta_Bw,\qquad (z-w)(0)=0.
\end{equation}
We look for a solution of the form $z-w=d_B\varphi$. 
We have $DJ(B)[d_B\varphi]=[J(B),\varphi]$ by gauge covariance, and therefore
\begin{equation}
 \mathcal L_B(d_B\varphi)=d_B\dot\varphi+[\dot B+J(B),\varphi]=d_B\dot\varphi.
\end{equation}
Thus it is enough to have $\dot\varphi=\delta_Bw$ and $\varphi(0)=0$, that is, $\varphi(t)=\int_0^t\delta_{B(s)}w(s)\,\dd s$. This is the DeTurck trick at the linear level, see \cite[Theorem~2.20]{Gross2017} for the same formula in the case of singular solutions on three-dimensional domains. For uniqueness we use the second variation of the action:
\begin{equation}
 \ip{DJ(B)[z]}{z}_{L^2}=\norm{d_Bz}_{L^2}^2
 +2\sum_{i<j}\int_{\T^d}\ip{F_{B,ij}}{[z_i,z_j]}\,\dd x.
\end{equation}
The last term is bounded below by $-C\norm{z}_{L^2}^2$. The energy estimate for the homogeneous equation and Gronwall's inequality give uniqueness.
\end{proof}

In the proof of \cref{prop:source-consistency} we transported the two terms of the residual to the midpoint of the link, where both are even in $h$. This did not use the heat equation. For an arbitrary smooth time-dependent connection $A$, with the notation of \eqref{eq:midpoint-force} and \eqref{eq:centered-average}, we set
\begin{equation}
 \mathcal D_h(A)=\bar{\mathcal J}_h(A)+\bar A_{A,h}\dot A.
 \label{eq:midpoint-residual-expansion}
\end{equation}
By \eqref{eq:holonomy-variation}, this is the normalized tangent residual of the exact sample of $A$ in the midpoint frame. It is smooth jointly in $h$, $t$ and $x$, also at $h=0$, where its value is $\dot A+J(A)$, and it is even in $h$. For the heat flow $B$ it is the difference $r_h$ in \eqref{eq:midpoint-difference}, which is of order $h^2$.

We now add corrections to $B$ that make this residual of any given even order. Since \eqref{eq:midpoint-residual-expansion} involves only the evolution equation, the initial values of the corrections are free. They will be chosen according to the initial data of the Wilson flow (see \cref{sec:initialization}).

\begin{proposition}[Corrected connections]
\label{prop:corrected-samples}
Let $\zeta_{2j}$, $j\ge1$, be smooth one-forms on $\T^d$. There are unique smooth one-forms $Z_{2j}$ on $[0,T]\times\T^d$ with $Z_{2j}(0)=\zeta_{2j}$ such that for every integer $m\ge1$ the corrected connection
\begin{equation}
 B_h^{[m]}=B+\sum_{j=1}^{m-1}h^{2j}Z_{2j}
 \label{eq:corrected-connection}
\end{equation}
satisfies $\mathcal D_h(B_h^{[m]})=O_{C^\infty}(h^{2m})$. They are determined successively by the linearized heat equations
\begin{equation}
 \mathcal L_BZ_{2j}=-f_{2j},
 \label{eq:correction-equations}
\end{equation}
where $f_{2j}$ is the coefficient of $h^{2j}$ in the Taylor expansion of $\mathcal D_h(B_h^{[j]})$.
\end{proposition}

\begin{proof}
Since $B_h^{[j]}$ is a polynomial in $h^2$ with smooth coefficients, the residual $\mathcal D_h(B_h^{[j]})$ is smooth jointly in $h$, $t$ and $x$, and even in $h$. In particular, its Taylor coefficients in $h$ are smooth one-forms on $[0,T]\times\T^d$. Suppose that it is of order $h^{2j}$ for some $j\ge1$. For $j=1$ this is \eqref{eq:midpoint-difference}. By evenness we have $\mathcal D_h(B_h^{[j]})=h^{2j}f_{2j}+O_{C^\infty}(h^{2j+2})$. For a smooth one-form $Z$ and a real parameter $\eta$, Taylor's formula gives
\begin{equation}
 \mathcal D_h(B_h^{[j]}+\eta Z)=\mathcal D_h(B_h^{[j]})+\eta\bigl(\mathcal L_BZ+O_{C^\infty}(h^2)\bigr)+O_{C^\infty}(\eta^2),
 \label{eq:correction-step}
\end{equation}
since the derivative in $\eta$ at $\eta=0$ is even in $h$, and at $h=0$ it is the linearization of $\dot A+J(A)$ at $B$. We set $Z=Z_{2j}$ and $\eta=h^{2j}$. Since $4j\ge2j+2$, we obtain
\begin{equation}
 \mathcal D_h(B_h^{[j+1]})=h^{2j}\bigl(f_{2j}+\mathcal L_BZ_{2j}\bigr)+O_{C^\infty}(h^{2j+2}).
\end{equation}
This is of order $h^{2j+2}$ if and only if \eqref{eq:correction-equations} holds. By \cref{lem:linearized-heat}, this equation has a unique solution with the initial value $\zeta_{2j}$. Since $f_{2j}$ depends only on $B$ and $Z_2,\ldots,Z_{2j-2}$, existence and uniqueness follow by induction.
\end{proof}

By uniqueness, a time-independent gauge transformation of $B$ transforms the $Z_{2j}$ by conjugation, if it does so for the $\zeta_{2j}$. With $\zeta_2=0$ the first correction is the field $Z_2$ in \eqref{eq:leading-correction}. As an example, let $G=U(1)$, and consider the heat flow
\begin{equation}
 B(t)=ia_0e^{-\mu t}\sin(2\pi x_1)\,\dd x^2,\qquad \mu=4\pi^2,
 \label{eq:abelian-example}
\end{equation}
with $a_0>0$. By \eqref{eq:leading-covariant-defect} we have $\mathcal E_2(B)=-\mu^2B/12$, and hence $Z_2(t)=t\mu^2B(t)/12$. This can also be seen directly. For fields of this form the Wilson equation is the discrete heat equation up to terms of order $h^4$, which come from the difference between the plaquette angle and its sine. Hence, up to such terms, the eigenvalue $\mu$ is replaced by $\lambda_h=4h^{-2}\sin^2(\pi h)=\mu-\frac1{12}\mu^2h^2+O(h^4)$, and we have
\begin{equation}
 e^{-\lambda_ht}=e^{-\mu t}\bigl(1+\tfrac1{12}t\mu^2h^2\bigr)+O(h^4).
\end{equation}
Thus the lattice solution decays more slowly than $B$, and $h^2Z_2$ is the leading term of the difference.

\subsection{Expansion of the lattice solution}
\label{sec:lattice-expansion}

By \cref{prop:corrected-samples}, the corrected connection $B_h^{[m]}$ has a residual of order $h^{2m}$. We now use it as the reference in the stability theorems, in place of $B$.

\begin{theorem}[Approximation by corrected connections]
\label{thm:trajectory-expansion}
Let $m\ge1$, and set
\begin{equation}
 c_h^{[m]}=h^{-1}\Log\mathcal A_h(B_h^{[m]}).
 \label{eq:corrected-logarithm}
\end{equation}
Let $V_h$ be the Wilson flow with initial value $\mathcal A_h(B_h^{[m]}(0))$. Then for every fixed $s\in\R$ and sufficiently small $h$ the normalized logarithm $p_h=h^{-1}\Log V_h$ is defined on $[0,T]$, and
\begin{equation}
 \sup_{0\le t\le T}\norm{p_h-c_h^{[m]}}_{H_h^s}+\norm{p_h-c_h^{[m]}}_{L^2(0,T;H_h^{s+1})}\le C_{m,s}h^{2m}.
 \label{eq:expansion-exact}
\end{equation}
More generally, the assertions \textup{(a)} and \textup{(b)} of \cref{thm:main} hold with $c_h^{[m]}$ in place of $c_h$, also in \eqref{eq:initial-discrepancy} and \eqref{eq:b-flow}, and with $h^{2m}$ in place of $h^2$.
\end{theorem}

\begin{proof}
The corrected reference is bounded in every fixed discrete Sobolev norm, by \cref{lem:sampling}. Its residual is obtained from $\mathcal D_h(B_h^{[m]})$ by transport to the source of the link, so it is $O(h^{2m})$ in every fixed discrete Sobolev norm. The assertions now follow from \cref{thm:stability,thm:prescribed-stability} exactly as in the proof of \cref{thm:main}.
\end{proof}

The second part of the theorem covers other initial data, such as the midpoint values considered in \cref{sec:initialization}. The next remark shows that the order two in \cref{thm:main} cannot be improved by gauge transformations.

\begin{remark}[Sharpness of the order]
\label{rem:sharpness}
Let $B$ be the Abelian solution \eqref{eq:abelian-example}, and let $V_h(0)=\mathcal A_h(B(0))$. Since the coefficients of $B$ and $Z_2$ do not depend on $x_2$, \eqref{eq:expansion-exact} with $m=2$ gives
\begin{equation}
 p_{h,2}-c_{h,2}=\tfrac1{12}t\mu^2h^2c_{h,2}+O(h^4)
\end{equation}
in the maximum norm. Write $p_{h,2}=i\vartheta$ and $c_{h,2}=i\beta$. By translation invariance both depend only on $n_1$. The holonomy of $V_h$ along a closed line in direction $2$ is $e^{i\vartheta(n_1)}$, and it does not change under gauge transformations. Thus if $V_h(t)^g=e^{ih\theta}$ with a real link field $\theta$, then the mean of $\theta_2$ along the line is congruent to $\vartheta(n_1)$ modulo $2\pi$, and for small $h$ it differs from $\beta(n_1)$ by at least $|\vartheta(n_1)-\beta(n_1)|$. Hence for every $t>0$ there is $c_t>0$ such that
\begin{equation}
 \norm{\theta_2-\beta}_{L_h^2}\ge\norm{\vartheta-\beta}_{L_h^2}\ge c_th^2
\end{equation}
for sufficiently small $h$ and every such $g$ and $\theta$.
\end{remark}

The theorem compares fields on one lattice. In order to combine the solutions on different meshes, we interpolate their logarithms from the link midpoints to the torus, by the operator $\mathcal I_h$ of \eqref{eq:midpoint-trig-reconstruction}. The interpolated connection has an expansion in even powers of $h$, with coefficients that do not depend on the mesh. Hence a suitable linear combination of the solutions on $m$ meshes cancels the terms of order $h^2,\ldots,h^{2m-2}$.

\begin{corollary}[Interpolation and Richardson extrapolation]
\label{cor:richardson-field}
For exact initial samples of $B(0)$ there are smooth mesh-independent one-forms $W_{2j}$ such that for every fixed $m\ge1$ and $s\in\R$,
\begin{equation}
 \mathcal I_hp_h=B+\sum_{j=1}^{m-1}h^{2j}W_{2j}
      +O(h^{2m})\quad\text{in }C([0,T];H^s)\cap L^2(0,T;H^{s+1}).
 \label{eq:even-field-expansion}
\end{equation}

For $m$ distinct positive integers $n_0,\ldots,n_{m-1}$ let $h_j$ and $w_j$ be as in \eqref{eq:richardson-weights}. The extrapolated field $\sum_j w_j\mathcal I_{h_j}p_{h_j}$ differs from $B$ by $O(h^{2m})$ in the norms of \eqref{eq:even-field-expansion}.
\end{corollary}

\begin{proof}
We take all $\zeta_{2j}=0$. By \eqref{eq:expansion-exact} and \eqref{eq:trig-bound}, the interpolants of $p_h$ and $c_h^{[m]}$ differ by $O(h^{2m})$ in the norms of \eqref{eq:even-field-expansion}. The components of $c_h^{[m]}$ are the midpoint values of the functions $\beta_h(B_h^{[m]})_i$ defined in \eqref{eq:segment-logarithm}. By \eqref{eq:interpolation-error}, the interpolant of $c_h^{[m]}$ therefore differs from $\beta_h(B_h^{[m]})$ by a quantity of arbitrarily high order. This function is smooth and even in $h$, and the $W_{2j}$ are its Taylor coefficients. Since $W_{2j}$ depends only on $B$ and $Z_2,\ldots,Z_{2j}$, it is independent of $m$. Finally \eqref{eq:richardson-weights} gives the Lagrange evaluation weights at zero for the nodes $n_j^{-2}$, so $\sum_j w_j n_j^{-2l}=\delta_{l0}$ for $0\le l<m$. Thus the terms of order $h^2,\ldots,h^{2m-2}$ cancel in the extrapolated field.
\end{proof}

The combination of the connections in \cref{cor:richardson-field} depends on the gauge, and requires the same trivialization on all the meshes. Here this is ensured by sampling the same connection $B(0)$.

\subsection{Action and Wilson loops}
\label{sec:observable-expansion}

\Cref{cor:richardson-field} concerns the connection itself. The Wilson action and the traces of the Wilson loops depend only on time, so they can be compared on different meshes without interpolation. We show that they also have expansions in even powers of $h$, and can therefore be extrapolated directly.

\begin{corollary}[Action and loop expansions]
\label{cor:richardson-observables}
For exact initial samples of $B(0)$ the Wilson action has an expansion
\begin{equation}
 S_h^W(V_h(t))=S(B(t))+\sum_{j=1}^{m-1}h^{2j}s_{2j}(t)+O(h^{2m})
 \label{eq:even-action-expansion}
\end{equation}
uniformly on $[0,T]$, where $s_{2j}$ are smooth mesh-independent functions.
The traces of fixed closed coordinate polygons exactly represented on the meshes likewise admit even expansions, with leading term $\tr U_B(\gamma)$. In particular their Richardson combinations with weights \eqref{eq:richardson-weights}, and the corresponding combination of the action values, have errors of order $2m$. These scalar assertions allow different gauge transformations on the different meshes.
\end{corollary}

\begin{proof}
By \eqref{eq:action-lipschitz} and \eqref{eq:expansion-exact} at an index $r>d/2$, the action of $V_h$ differs from the action of $\mathcal A_h(B_h^{[m]})$ by $O(h^{2m})$. The latter is the periodic quadrature of a uniformly smooth even centered density. The error of quadrature is of arbitrarily high order for such families: only the Fourier coefficients at nonzero integer multiples of $N$ contribute to the error. Thus Taylor expansion of $\bar S_h(B_h^{[m]})$ gives \eqref{eq:even-action-expansion}, where $\bar S_h$ is the integral over the torus of the continuously based Wilson density. For any lattice path of bounded length, \eqref{eq:path-lipschitz} gives
\begin{equation}
 \norm{V_h(t)(\gamma)-U_{B_h^{[m]}(t)}(\gamma)}_{\rm HS}
 \le C\operatorname{length}(\gamma)h^{2m}.
\end{equation}
For a fixed polygon the transport $U_{B_h^{[m]}(t)}(\gamma)$ is smooth and even in $h$ by smooth parameter dependence of the transport equation. Its expansion and the trace identity prove the remaining assertion by the moment conditions for the weights. Gauge invariance of the actions and closed traces gives the last statement.
\end{proof}

The leading coefficient of the action is
\begin{equation}
 s_2=\ip{J(B)}{Z_2}_{L^2}-\tfrac1{24}\sum_{i,j}\norm{D_iF_{B,ij}}_{L^2}^2.
 \label{eq:leading-action}
\end{equation}
The first term comes from the error of the flow, since $J(B)$ is the gradient of the action. The second term is the error of the plaquette action on the exact sample of $B$, see \cite[\S3.4]{RamosSint2016}. A modification of the flow equation affects only the first term, and the observable has to be improved separately. Extrapolation removes both terms at once.

\begin{remark}[Extrapolation on coarse links]
The connection can also be extrapolated without interpolation. For exact initial samples, let $H_j(e,t)$ be the product of the $n_j$ link variables of $V_{h_j}$ along a link $e$ of the lattice of mesh size $h$. By \eqref{eq:path-lipschitz} it differs from the transport of $B_{h_j}^{[m]}(t)$ along $e$ by $O(h^{2m+1})$. The logarithm of this transport divided by $h$ is a smooth function of $h$ and $h_j$ up to $h=0$, and it is even in $h_j$. Therefore the weights \eqref{eq:richardson-weights} give
\begin{equation}
 \sum_j w_j h^{-1}\Log H_j(e,t)=h^{-1}\Log\mathcal A_h(B(t))_e+O(h^{2m}).
\end{equation}
\end{remark}

\subsection{Initial data}
\label{sec:initialization}

So far the Wilson flow has been started from the exact sample of $B(0)$, which requires the parallel transports along all the links. We now show that extrapolation works also with simpler initial data, such as the midpoint values of $B(0)$. This completes the proof of \cref{thm:intro-richardson}. Then we give a simple formula for initial link variables that agree with the exact sample to order four, for methods on a single mesh. Finally, we discuss extrapolation when only one lattice field is given.

\begin{corollary}[Extrapolation with other initial data]
\label{cor:initial-data}
Let $m\ge1$, and suppose that the normalized logarithms of the initial link variables satisfy
\begin{equation}
 h^{-1}\Log V_h(0)=\Bigl(B(0)+\sum_{j=1}^{m-1}h^{2j}\alpha_{2j}\Bigr)\Big|_{\rm mid}
            +O(h^{2m})
 \label{eq:initial-expansion}
\end{equation}
in every fixed discrete Sobolev norm, with smooth one-forms $\alpha_{2j}$ independent of $h$, where the subscript denotes the values at the link midpoints. Then the expansions \eqref{eq:even-field-expansion} and \eqref{eq:even-action-expansion}, and that of the traces in \cref{cor:richardson-observables}, hold with other coefficients of the positive powers of $h$. In particular, the extrapolated quantities have errors of order $h^{2m}$.
\end{corollary}

\begin{proof}
We choose the $\zeta_{2j}$ in \cref{prop:corrected-samples} so that $\beta_h(B(0)+\sum_{j<m}h^{2j}\zeta_{2j})$ has the coefficients $\alpha_{2j}$ up to order $h^{2m-2}$. This is possible successively, since the coefficient of order $2j$ is $\zeta_{2j}$ plus a smooth expression in $B(0)$ and $\zeta_2,\ldots,\zeta_{2j-2}$. Then the initial value differs from $c_h^{[m]}(0)$ by $O(h^{2m})$ in every fixed discrete Sobolev norm. By the second part of \cref{thm:trajectory-expansion}, applied at a sufficiently large index, the estimate \eqref{eq:expansion-exact} holds for $V_h$. The proofs of \cref{cor:richardson-field,cor:richardson-observables} now apply.
\end{proof}

For the midpoint values we have $\alpha_{2j}=0$ for all $j$, and there is no remainder. Together with \cref{cor:richardson-field,cor:richardson-observables} this proves \cref{thm:intro-richardson}.

The expansion \eqref{eq:initial-expansion} cannot be replaced by a bound of order two on the initial error. For example, let $B=0$, let $X\in\g$ be nonzero, and take the normalized initial logarithm to be the constant one-form $h^2(-1)^l X\,\dd x^1$ on the sequence $h=2^{-l}$. All the plaquettes are the identity, so the Wilson flow is stationary on each mesh. The extrapolation $(4\mathcal I_{h/2}p_{h/2}-\mathcal I_hp_h)/3$ has error of size $2h^2|X|/3$.

Next we compare the midpoint values with the exact sample. For a smooth connection $A$ we have
\begin{equation}
 \beta_h(A)_i=A_i+h^2 \beta^{(2)}(A)_i+O_{C^\infty}(h^4),\qquad
 \beta^{(2)}(A)_i=\tfrac1{24}\pa_i^2 A_i+\tfrac1{12}[A_i,\pa_i A_i].
 \label{eq:leading-midpoint-coeff}
\end{equation}
The two terms of $\beta^{(2)}$ come from the average of $A_i$ over the link and from the first commutator in the Magnus expansion of the logarithm, respectively. Thus $W_2=Z_2+\beta^{(2)}(B)$ in \cref{cor:richardson-field}, and the midpoint values correspond to $\zeta_2=-\beta^{(2)}(B(0))$. In general they differ from the exact sample by an error of order two, which limits the accuracy on a single mesh. The following initial values remove this error.

\begin{proposition}[Initial values of order four]
\label{prop:fourth-order-initial}
Let $A$ be a smooth connection on $\T^d$, and for the link from $x=hn$ to $x+he_i$ set
\begin{equation}
 V_i(n)=\exp\Bigl(\frac h6\bigl(A_i(x)+4A_i(x+\tfrac h2e_i)+A_i(x+he_i)\bigr)+\frac{h^2}{12}\bigl[A_i(x),A_i(x+he_i)\bigr]\Bigr).
 \label{eq:fourth-order-initial}
\end{equation}
Then $h^{-1}\Log V$ differs from $h^{-1}\Log\mathcal A_h(A)$ by $O(h^4)$ in every fixed discrete Sobolev norm.
\end{proposition}

\begin{proof}
The exponent divided by $h$ is a smooth function of $h$ and the midpoint of the link. It is even in $h$, since changing the sign of $h$ interchanges the endpoints. Its Taylor expansion at the midpoint gives $A_i+\frac{h^2}{24}\pa_i^2A_i+\frac{h^2}{12}[A_i,\pa_iA_i]+O_{C^\infty}(h^4)$, which agrees with \eqref{eq:leading-midpoint-coeff}. The claim follows from \cref{lem:sampling}.
\end{proof}

Up to terms of higher order, \eqref{eq:fourth-order-initial} is one step of the fourth-order Magnus method with Simpson's rule for the parallel transport along the link, see \cite{BlanesCasasRos2000}. It can be used for lattice flows with consistency of order four, in particular for the Zeuthen flow \cite{RamosSint2016}, where we take $A=B(0)$. Another possibility is to divide each link into $n$ parts and to multiply the exponentials of the midpoint values on the parts, as in \cite{JahnMooreRobaina2019} with $n\approx40$. For fixed $n$ the error is again of order two in $h$, with a constant smaller by the factor $n^{-2}$. The modified initial condition proposed in \cite{RamosSint2016} has a different purpose, since it belongs to the improvement of the lattice action from which the initial field is sampled.

\begin{remark}[Extrapolation from a single lattice field]
\label{rem:single-field}
Extrapolation does not need more initial data than a computation on one mesh. Let $N$ be even, and suppose that the given link variables on the mesh $h$ are the parallel transports of a smooth connection. Then the products of two consecutive link variables are the parallel transports of the same connection on the mesh $2h$. We can run the Wilson flow from both lattice fields, and combine the results with the weights $4/3$ and $-1/3$. With explicit time stepping, the additional cost is about $2^{-d-2}$ of the cost on the mesh $h$. This argument uses the smoothness of the connection. If the given field is rough at the scale of the mesh, as for configurations sampled from a lattice measure, then the errors on the two meshes need not have the same leading coefficient.
\end{remark}

\subsection{A numerical example}
\label{sec:example}

We illustrate the orders of convergence in a small example, and compare extrapolation with the Zeuthen flow on the same data. Let $d=2$, $G=SU(2)$, and $X_a=-\frac i2\sigma_a$ with the Pauli matrices $\sigma_a$. The initial connection $B(0)=B_1\,\dd x^1+B_2\,\dd x^2$ is given by
\begin{equation}
\begin{aligned}
 B_1&=4\sin(2\pi x_2)X_1+2\cos(2\pi(x_1-x_2))X_2,\\
 B_2&=2\sin(2\pi(x_1+x_2))X_1+2X_2+4\cos(2\pi x_1)X_3.
\end{aligned}
\end{equation}
\Cref{tab:example} shows the errors of two gauge-invariant quantities at $t=0.01$, the action and the trace of the transport around the boundary $\gamma$ of the square $[0,\frac12]^2$. Their lattice values are compared directly with $S(B(t))$ and $\tr U_{B(t)}(\gamma)$, and no interpolation is needed. We consider the Wilson flow on the mesh $h=1/N$, its extrapolation from the meshes $h,2h$ and $h,2h,4h$, and the Zeuthen flow of \cite{RamosSint2016} on the mesh $h$. In the last case the action is evaluated by the improved lattice action from which the flow is constructed, with weights $\frac53$ for the plaquettes and $-\frac1{12}$ for the $1\times2$ rectangles. All flows start from exact samples of $B(0)$, where those on the meshes $2h$ and $4h$ are formed from products of link variables on the mesh $h$, as in \cref{rem:single-field}. We apply the classical Runge--Kutta method of order four to the link variables, written as unit quaternions and normalized after each step, with time step $0.04h^2$. Halving the time step for $N\le64$ did not change the digits shown. The reference values $S(B(t))\approx70.07$ and $\tr U_{B(t)}(\gamma)\approx-0.2259$ are extrapolated from the Wilson flow on the four meshes with $N=32,\ldots,256$, and agree with those extrapolated from the Zeuthen flow up to $4\cdot10^{-9}$.

\begin{table}[htbp]
\centering
\small
\begin{tabular}{r@{\quad}cccc@{\quad}cccc}
 \hline\rule{0pt}{2.6ex}
 & \multicolumn{4}{c}{Action} & \multicolumn{4}{c}{Trace of the loop}\\
 $N$ & $h$ & $h,2h$ & $h,2h,4h$ & Zeuthen & $h$ & $h,2h$ & $h,2h,4h$ & Zeuthen\\
 \hline\rule{0pt}{2.6ex}
 16 & $4.3\cdot10^{-2}$ & $5.4\cdot10^{-3}$ & $2.4\cdot10^{-2}$ & $1.6\cdot10^{-2}$ & $3.0\cdot10^{-4}$ & $1.4\cdot10^{-5}$ & $1.9\cdot10^{-5}$ & $1.1\cdot10^{-4}$\\
 32 & $1.1\cdot10^{-2}$ & $6.9\cdot10^{-4}$ & $3.8\cdot10^{-4}$ & $1.0\cdot10^{-3}$ & $7.8\cdot10^{-5}$ & $6.1\cdot10^{-6}$ & $5.6\cdot10^{-6}$ & $8.1\cdot10^{-6}$\\
 64 & $2.8\cdot10^{-3}$ & $4.9\cdot10^{-5}$ & $5.5\cdot10^{-6}$ & $6.5\cdot10^{-5}$ & $2.0\cdot10^{-5}$ & $4.5\cdot10^{-7}$ & $7.7\cdot10^{-8}$ & $5.3\cdot10^{-7}$\\
 128 & $7.1\cdot10^{-4}$ & $3.1\cdot10^{-6}$ & $8.5\cdot10^{-8}$ & $4.1\cdot10^{-6}$ & $5.0\cdot10^{-6}$ & $2.9\cdot10^{-8}$ & $1.2\cdot10^{-9}$ & $3.4\cdot10^{-8}$\\
 \hline
\end{tabular}
\caption{Errors at $t=0.01$ for the Wilson flow on the mesh $h=1/N$, its extrapolation from two and three meshes, and the Zeuthen flow (absolute values).}
\label{tab:example}
\end{table}

On the finer meshes the errors decrease with orders two, four and six for the Wilson flow and its extrapolations, and with order four for the Zeuthen flow. Extrapolation from two meshes is about as accurate as the Zeuthen flow. A third mesh gives a further improvement for $N\ge64$, whereas for $N=16$ the mesh $4h=\frac14$ is too coarse. If the action of the Zeuthen flow is evaluated by the plaquette action, then its error is of order two, and equals $1.1\cdot10^{-2}$ for $N=128$. If all the flows are started from the midpoint values instead of the exact samples, then the orders of the Wilson flow and of its extrapolations are the same, whereas the order of the Zeuthen flow drops to two.

\section{Stability at the critical index}
\label{sec:critical}

The condition $r>d/2$ in \cref{thm:stability} allows us to use $H_h^r$ as an algebra. In this section we show that the stability of the modified flow persists down to $r=d/2-1$. This is the scale-critical Sobolev index for the continuum connection under the rescaling $B(t,x)\mapsto\lambda B(\lambda^2t,\lambda x)$ on $\R^d$. For $d=3$, continuum solutions with initial data of this regularity are studied in \cite{Gross2022}.

As in \cref{sec:prescribed-gauge}, we fix $r$ and write $\abs{v}_s=\norm{v}_{H_h^{r+s}}$. For two link fields $b,c$ we put $e=b-c$. The proof is based on two observations. The first concerns the quadratic part of the curvature. In the equation for the error $e$ it gives rise to products of two components of $e$, preceded by one derivative. In the energy estimate in $H_h^r$ we move this derivative to the other factor $e$, and we have to bound the product in $H_h^r$. For $r\ge d/2-1$, the product estimate \eqref{eq:discrete-product} gives
\begin{equation}
 \abs{vw}_0\le C\abs{v}_{1/2}\abs{w}_{1/2},\qquad
 \abs{vw}_{-1/2}\le C\abs{v}_{1/2}\abs{w}_0,
 \label{eq:relative-products}
\end{equation}
and by interpolation we have
\begin{equation}
 \abs{e}_{1/2}^2\le\abs{e}_0\abs{e}_1,\qquad
 \abs{e}_0\le\abs{e}_{1/2}\le\abs{e}_1.
 \label{eq:error-interpolation}
\end{equation}
Hence a product of two components of $e$ is bounded in $H_h^r$ by $C\abs{e}_0\abs{e}_1$. For $d=2$ and $r=0$ this is the discrete form of Ladyzhenskaya's inequality. The quadratic terms therefore contribute at most $C\abs{e}_0\abs{e}_1^2$ to the energy estimate. This has the strength of the dissipation $\abs{e}_1^2$, and it can be absorbed as long as $\abs{e}_0$ is small. If the reference is bounded in $H_h^{r+1/2}$, its products with $e$ contribute a lower power of $\abs{e}_1$, so this bound may be large. The second estimate in \eqref{eq:relative-products} is for the products of a link field with the curvature, where there is no derivative to move.

The second observation concerns the terms of degree three and higher in the curvature, which have no counterpart in the continuum. The lattice curvature is $h^{-2}$ times an analytic function of $hb$. This reflects the scaling of the continuum equation, since $hb$ is scale invariant and the curvature has degree two. A term with $k$ factors of $b$ therefore carries the factor $h^{k-2}$, so all but two of its factors have the form $hb$. The field $b$ need not be bounded in the maximum norm. However, $hb$ is bounded in $H_h^{r+1}$ if $b$ is bounded in $H_h^r$, since $h$ compensates for one derivative. For $r=d/2-1$ the space $H_h^{r+1}$ fails to be an algebra uniformly in $h$, and we replace it by its intersection $X_h^{r+1}$ with the discrete Wiener algebra, defined in \eqref{eq:wiener-space}. We need two facts from \cref{app:discrete-calculus}. For $r\ge d/2-1$, the space $X_h^{r+1}$ is an algebra, which acts by multiplication on $H_h^r$ and $H_h^{r\pm1/2}$, with bounds independent of $h$. Moreover, for every lattice field $v$ we have
\begin{equation}
 \norm{hv}_{X_h^{r+1}}\le C\abs{v}_0,\qquad
 \norm{hv}_{X_h^{r+1}}\le Ch^{1/2}\abs{v}_{1/2}.
 \label{eq:scaled-field}
\end{equation}

\subsection{Stability at lower indices}

We first estimate the curvature. The smallness assumption on $hb$ and $hc$ in the next lemma will follow from \eqref{eq:scaled-field}, if $\abs{e}_0$ and $h$ are small.

\begin{lemma}[Curvature estimates]
\label{lem:lower-quadratic}
Let $d\ge2$, $r\ge d/2-1$ and $M\ge1$. Suppose that $b,c$ are $\g$-valued link fields with $\abs{c}_{1/2}\le M$, $\abs{e}_0\le1$, and
\begin{equation}
 \norm{hb}_{X_h^{r+1}}+\norm{hc}_{X_h^{r+1}}\le\rho,
\end{equation}
where $\rho>0$ is a sufficiently small constant depending on $d,G,r$. Then we have
\begin{equation}
 \abs{\tilde Q_h(c)}_0\le C_M,\qquad
 \abs{\tilde Q_h(b)-\tilde Q_h(c)}_0\le C_M\bigl(\abs{e}_{1/2}+\abs{e}_{1/2}^2\bigr),
 \label{eq:lower-quadratic}
\end{equation}
and the same estimates hold for the projected remainder $Q_h$. For $F_b=F_{e^{hb},h}$ and $F_c=F_{e^{hc},h}$ we have the bounds
\begin{equation}
 \abs{F_c}_0\le C_M(1+\abs{c}_1),\qquad \abs{F_b-F_c}_0\le C_M\abs{e}_1.
\end{equation}
The constants are independent of $h$.
\end{lemma}

\begin{proof}
By \eqref{eq:scaled-field}, we have $\norm{he}_{X_h^{r+1}}\le C\abs{e}_0$. Therefore analytic series in the scaled fields are uniformly bounded as multipliers, and their differences are bounded by $C\abs{e}_0$. Here and below we assume that $\rho$ is small enough for the absolute series of the analytic functions involved.

In the expansion \eqref{eq:Q-series}, each word of degree $k\ge2$ consists of two unscaled shifted components of $b$ followed by $k-2$ components of $hb$, in their original order. The sum of the absolute coefficients of degree $k$ is at most $4^k/k!$. We consider the difference between such a word and its value at $b=c$. The terms with one error factor in the leading pair are bounded in $H_h^r$ by $CM\abs{e}_{1/2}$, and those with two error factors by $C\abs{e}_{1/2}^2$. In the remaining terms the leading pair is a product of two components of $c$, and the difference of the scaled factors contributes $C\abs{e}_0\le C\abs{e}_{1/2}$. Summing the absolute series, we obtain \eqref{eq:lower-quadratic}. The estimates for $Q_h$ follow by projection. The curvature estimates follow from \eqref{eq:projected-curvature-expansion}, since \eqref{eq:error-interpolation} and $\abs{e}_0\le1$ imply $\abs{e}_{1/2}+\abs{e}_{1/2}^2\le2\abs{e}_1$.
\end{proof}

We next estimate the terms of the error equation that involve the inverse exponential differential and the corrections $K_b$, $M_b$ in \eqref{eq:covariant-corrections}. The inverse exponential differential multiplies the second differences $\Delta_he$, which are bounded only in $H_h^{r-1}$. The first estimate in \eqref{eq:lower-dexp} shows that all its terms except the identity gain half a derivative, with a factor that involves $\abs{e}_{1/2}$.

\begin{lemma}[Nonlinear estimates at lower indices]
\label{lem:lower-nonlinear}
Under the hypotheses of \cref{lem:lower-quadratic}, write $\psi_b=\dexp_{hb}^{-1}$ and $\psi_c=\dexp_{hc}^{-1}$. For every $\g$-valued link field $v$ we have
\begin{equation}
 \abs{(\psi_b-I)v}_{-1/2}\le C\bigl(M+\abs{e}_{1/2}\bigr)\abs{v}_{-1},\qquad
 \abs{(\psi_b-\psi_c)v}_{-1/2}\le C\abs{e}_{1/2}\abs{v}_{-1}.
 \label{eq:lower-dexp}
\end{equation}
Put $J_c=J_h^W(e^{hc})$ and
\begin{equation}
 L_1=\delta_0(Q_h(b)-Q_h(c)),\qquad
 L_0=K_bF_b-K_cF_c+M_b\delta_0e .
\end{equation}
Then we have $\abs{J_c}_{-1}\le C_M(1+\abs{c}_1)$ and
\begin{equation}
\begin{aligned}
 \abs{L_1}_{-1}&\le C_M\bigl(\abs{e}_{1/2}+\abs{e}_{1/2}^2\bigr),\\
 \abs{L_0}_{-1/2}&\le C_M\bigl((1+\abs{c}_1)\abs{e}_{1/2}+(1+\abs{e}_{1/2})\abs{e}_1\bigr).
\end{aligned}
 \label{eq:lower-forces}
\end{equation}
\end{lemma}

\begin{proof}
We write $\psi(Z)=1/\varphi(Z)$ near zero, so that $\psi_b=\psi(\ad_{hb})$. In each nonconstant term of its series we separate one factor $\ad_b$, and transfer the corresponding factor $h$ to the argument $v$. In a difference of two powers we do the same with the factor $\ad_e$. The scaled factors act on $H_h^r$ before the separated commutator and on $H_h^{r-1/2}$ after it. The inverse estimate $\abs{hv}_0\le C\abs{v}_{-1}$ and the second product estimate in \eqref{eq:relative-products} now give \eqref{eq:lower-dexp}, on summing the absolute series.

The estimate for $L_1$ follows from \cref{lem:lower-quadratic}. By \eqref{eq:relative-products} and the structure of the corrections $K_b,M_b$, we have
\begin{equation}
\begin{aligned}
 \abs{K_bF}_{-1/2}&\le C\bigl(M+\abs{e}_{1/2}\bigr)\abs{F}_0,\qquad
 \abs{M_b\chi}_{-1/2}\le C\bigl(M+\abs{e}_{1/2}\bigr)\abs{\chi}_0,\\
 &\qquad\abs{(K_b-K_c)F}_{-1/2}\le C_M\abs{e}_{1/2}\abs{F}_0
\end{aligned}
\end{equation}
for plaquette fields $F$ and site fields $\chi$. In the last estimate, the difference of the unscaled commutators contributes $C\abs{e}_{1/2}$, and the difference of the analytic coefficients contributes $C\abs{e}_0$ times the bound for the reference. We write $K_bF_b-K_cF_c=K_b(F_b-F_c)+(K_b-K_c)F_c$. The curvature estimates of \cref{lem:lower-quadratic} and $\abs{\delta_0e}_0\le\abs{e}_1$ then give the bound for $L_0$. Finally, the bound for $J_c$ follows from $J_c=\delta_0F_c+K_cF_c$.
\end{proof}

With these estimates the energy argument of \cref{thm:stability} can be carried out at the lower indices. The reference now needs more regularity relative to $r$, because $\abs{c}_{1/2}$ and $\abs{c}_1$ enter the estimates.

\begin{theorem}[Stability at lower Sobolev indices]
\label{thm:lower-stability}
Assume the hypotheses of \cref{thm:stability}, with $d/2-1\le r\le d/2$ in place of $r>d/2$ and the reference bound replaced by
\begin{equation}
 \norm{c_h}_{L^\infty(0,T;H_h^{r+1/2})}
 +\norm{c_h}_{L^2(0,T;H_h^{r+1})}\le M.
\end{equation}
There are $h_0,\eta,C_T>0$, depending on $d,G,r,M,T$, such that if $0<h<h_0$ and $\kappa_h\le\eta$, the modified equation \eqref{eq:b-flow} with initial value $b_h^0$ has a unique solution $b_h$ on $[0,T]$ satisfying \eqref{eq:stability-estimate}. If $V_h$ is the Wilson flow with initial value $e^{hb_h^0}$, there is a gauge transformation $q_h$ with $q_h(0)=I$ such that $V_h^{q_h}=e^{hb_h}$.
\end{theorem}

\begin{proof}
We suppress the mesh index, and use the notation of the preceding lemmas with $b=b_h(t)$ and $c=c_h(t)$. We may assume that $M\ge1$. By \eqref{eq:scaled-field}, we have
\begin{equation}
 \norm{hb}_{X_h^{r+1}}+\norm{hc}_{X_h^{r+1}}
 \le C\bigl(\abs{e}_0+h^{1/2}M\bigr).
\end{equation}
We choose a fixed radius $0<\alpha\le1$ and $h_0$ small enough that the hypotheses of the lemmas and the logarithm chart conditions hold for $\abs{e}_0\le\alpha$ and $h<h_0$. In particular, for $\kappa_h<\alpha$ the modified equation has a unique local solution. We estimate it as long as $\abs{e}_0\le\alpha$.

Subtracting the reference equation from the modified equation before expanding the inverse differentials, we obtain
\begin{equation}
 \dot e=-\psi_b(\Delta_he+L_1+L_0)
       +(\psi_c-\psi_b)J_c-\psi_cR_h .
\end{equation}
We pair this equation with $e$ in $H_h^r$, and use the duality estimates
\begin{equation}
 \abs{\ip{v}{e}_{H_h^r}}\le\abs{v}_{-1}\abs{e}_1,\qquad
 \abs{\ip{v}{e}_{H_h^r}}\le\abs{v}_{-1/2}\abs{e}_{1/2}.
\end{equation}
In the principal term we write $\psi_b=I+(\psi_b-I)$. By \eqref{eq:flat-estimates}, the contribution of $-\Delta_he$ is $-\abs{e}_1^2+\abs{e}_0^2$. By the first duality estimate, the contribution of $L_1$ is at most $C_M(\abs{e}_{1/2}+\abs{e}_{1/2}^2)\abs{e}_1$. Since $\abs{\Delta_he+L_1}_{-1}\le C_M\abs{e}_1$, \cref{lem:lower-nonlinear} and the second duality estimate bound the correction from $\psi_b-I$ by $C_M(1+\abs{e}_{1/2})\abs{e}_{1/2}\abs{e}_1$. As $\psi_b$ is bounded on $H_h^{r-1/2}$, the second duality estimate also bounds the terms with $L_0$ and $J_c$ by
\begin{equation}
 C_M\bigl((1+\abs{c}_1)\abs{e}_{1/2}^2+(1+\abs{e}_{1/2})\abs{e}_{1/2}\abs{e}_1\bigr).
\end{equation}
For the residual, we write $\psi_cR_h=R_h+(\psi_c-I)R_h$. The two duality estimates and \eqref{eq:lower-dexp} give the bound $C_M\abs{R_h}_{-1}\abs{e}_1$.

Collecting the estimates and using $\abs{e}_{1/2}^2\le\abs{e}_0\abs{e}_1$, we obtain
\begin{equation}
 \frac12\frac{\dd}{\dd t}\abs{e}_0^2+\abs{e}_1^2
 \le\abs{e}_0^2+C_M\bigl(\abs{e}_{1/2}\abs{e}_1+\abs{e}_0\abs{e}_1^2
    +(1+\abs{c}_1)\abs{e}_0\abs{e}_1+\abs{R_h}_{-1}\abs{e}_1\bigr).
 \label{eq:lower-force-gauge}
\end{equation}
Since $\abs{e}_{1/2}\abs{e}_1\le\abs{e}_0^{1/2}\abs{e}_1^{3/2}$, Young's inequality bounds the first term in parentheses by a small multiple of $\abs{e}_1^2$ and a multiple of $\abs{e}_0^2$. Reducing $\alpha$ if necessary, we absorb the term $\abs{e}_0\abs{e}_1^2$. Applying Young's inequality to the last two terms, we get
\begin{equation}
 \frac{\dd}{\dd t}\abs{e}_0^2+c_0\abs{e}_1^2
 \le C_M\bigl(1+\abs{c}_1^2\bigr)\abs{e}_0^2+C_M\abs{R_h}_{-1}^2,
\end{equation}
where $c_0>0$ is independent of $h$. Since $\abs{c}_1$ is bounded by $M$ in $L^2(0,T)$, Gronwall's inequality and integration give \eqref{eq:stability-estimate} as long as $\abs{e}_0\le\alpha$. For sufficiently small $\kappa_h$ the estimate gives $\abs{e}_0\le\alpha/2$. The fields remain in the region of analyticity, so the continuation argument of \cref{thm:stability} applies. The assertion for the Wilson flow follows from \cref{prop:gauge-back}.
\end{proof}

\subsection{Convergence at lower indices}

For a smooth heat flow, \cref{thm:second-order-consistency} bounds the residual in $\kappa_h$. This gives the following extension of our results on the modified flow, and of \cref{cor:observables}.

\begin{corollary}[Convergence at lower indices]
\label{cor:lower-convergence}
Suppose that the assumptions of \cref{thm:main} hold with $d/2-1\le r\le d/2$ in place of $r>d/2$. Then for sufficiently small $h$ the solution $b_h$ of \eqref{eq:b-flow} with initial value $b_h^0$ is defined on $[0,T]$, there is a gauge transformation $q_h$ with $q_h(0)=I$ and $V_h^{g_h^0q_h}=e^{hb_h}$, and
\begin{equation}
 \sup_{0\le t\le T}\norm{b_h-c_h}_{H_h^r}+\norm{b_h-c_h}_{L^2(0,T;H_h^{r+1})}\le C_T(\eps_h+h^2).
 \label{eq:lower-field-estimate}
\end{equation}
The estimate \eqref{eq:reconstruction-error} for the interpolated connection holds as stated. For the action, and for the Wilson loop of a polygon $\gamma$ as in \cref{cor:observables}, we have
\begin{equation}
\begin{aligned}
 \int_0^T\abs{S_h^W(V_h(t))-S(B(t))}\,\dd t&\le C_T(\eps_h+h^2),\\
 \int_0^T\abs{\tr V_h(t)(\gamma)-\tr U_{B(t)}(\gamma)}\,\dd t&\le C_{T,\gamma}(\eps_h+h^2).
\end{aligned}
 \label{eq:lower-observables}
\end{equation}
The estimates uniform in time also hold, \eqref{eq:flowed-action-convergence} if $r\ge1$, and \eqref{eq:wilson-loop-convergence} if $r>(d-1)/2$. The estimate \eqref{eq:lower-field-estimate} also extends to the corrected references $c_h^{[m]}$ as in \cref{thm:trajectory-expansion}, with right side $C_{T,m}(\eps_h+h^{2m})$.
\end{corollary}

\begin{proof}
The field estimates follow from \cref{thm:lower-stability} and the bounds on the residuals of the two references. The proof of \eqref{eq:reconstruction-error} applies with \eqref{eq:lower-field-estimate} in place of \eqref{eq:main-field-estimate}.

For the action, the field estimate and the smoothness of the reference ensure the hypotheses of \cref{lem:lower-quadratic} for sufficiently small $h$. Write $e=b_h-c_h$. Since $r\ge0$, \eqref{eq:lower-quadratic} gives
\begin{equation}
 \abs[\big]{\sqrt{2S_h^W(e^{hb_h})}-\sqrt{2S_h^W(e^{hc_h})}}
 \le\norm{d_0e}_{L_h^2}+\norm{\tilde Q_h(b_h)-\tilde Q_h(c_h)}_{L_h^2}\le C\norm{e}_{H_h^{r+1}}.
\end{equation}
Thus the difference of the square roots is $O(\eps_h+h^2)$ in $L^2(0,T)$. The reference square root is uniformly bounded, so Cauchy--Schwarz gives the corresponding $L^1(0,T)$ bound for the action difference. If $r\ge1$, then $2r\ge d/2$ and the product estimate \eqref{eq:discrete-product} gives $H_h^r\cdot H_h^r\to L_h^2$, including equality when $d=4$, $r=1$. Applying it to the two unscaled factors of the words in $\tilde Q_h(b_h)-\tilde Q_h(c_h)$, and using the scaled multiplier bounds on the tails, we can replace the right-hand side by $C\norm{e}_{H_h^r}$. The square-root estimate is then uniform in time, and so is the action estimate. In both cases \eqref{eq:action-consistency} bounds the difference between the exact sample action and $S(B)$ by $O(h^2)$.

For the Wilson loops we need a bound for the sum of $\abs{e}$ over the links of $\gamma$. Let $u$ be a lattice field and $s>(d-1)/2$. On a coordinate line in the first direction, the Fourier coefficients of $u$ with respect to $n_1$ are $\sum_{m'}\tilde u(m_1,m')e^{2\pi ihm'\cdot n'}$, where the prime denotes the remaining $d-1$ variables. Since the sums $\sum_{m'}(1+\lambda_h(m_1,m'))^{-s}$ are bounded uniformly in $h$ and $m_1$, the Cauchy--Schwarz inequality and Parseval's identity in $n_1$ give
\begin{equation}
 h\sum_{n_1}\abs{u(n_1,n')}^2\le C\norm{u}_{H_h^s}^2 .
 \label{eq:line-trace}
\end{equation}
The other directions are treated in the same way. The link variables of $e^{hb_h}$ and $e^{hc_h}$ differ by at most $h\abs{e}$, so by telescoping as in \eqref{eq:path-lipschitz} the transports along $\gamma$ differ by at most the sum of $h\abs{e}$ over the links of $\gamma$. By \eqref{eq:line-trace} this is at most $C_\gamma\norm{e}_{H_h^s}$. We take $s=r+1\ge d/2$ for the time-integrated estimate, and $s=r$ for the uniform one. The transports of $c_h$ and $B$ along $\gamma$ agree exactly.
\end{proof}

At the lowest indices the estimates uniform in time fail, because the initial action and the initial Wilson loops are not controlled. For the action let $d=2,3$ and $r<1$. On a sequence with $4\mid N$, the Abelian perturbation $b_2=i\eps h^r\sin(\pi n_1/2)$ of the zero connection has $H_h^r$ norm of order $\eps$ and action of order $\eps^2h^{2r-2}$ for small $\eps$. If $\eps=h^{(1-r)/2}$, then the norm tends to zero and the action at $t=0$ is unbounded. This perturbation decays like $e^{-2t/h^2}$, in agreement with the time-integrated estimate.

For the Wilson loops let $r\le(d-1)/2$. For $G=U(1)$ and a small constant $a>0$, let $b_1=ia$ on the links of a single closed coordinate line, and $b=0$ on all the other links. Then $\norm{b}_{H_h^r}\le Cah^{(d-1)/2-r}$ tends to zero if $r<(d-1)/2$, while the transport along this line is equal to $e^{ia}$. For $r=(d-1)/2$ the same happens, with a norm of order $a(\log N)^{-1/2}$, if $b_1$ is equal to $ia$ on this line, constant in its direction, and has Fourier coefficients in the other variables proportional to $(1+\lambda_h)^{-r}$.

\subsection{Obstruction in the initial gauge}

The situation is different for the Wilson flow in the initial gauge, which has no smoothing effect along the gauge orbits. Every pure gauge connection is stationary, however fast it oscillates. For the continuum equation this is discussed in \cite[Section~1]{Gross2017}. The curvature of a smooth pure gauge $A$ vanishes, so $\dd A=-A\wedge A$. If $A$ is small in $H^r$ with $r>d/2$, then $\dd A$ is also small in $H^r$, since $H^r$ is an algebra. For $r\le d/2$ this fails if the Lie algebra is non-Abelian, and then the transverse part of $A$ need not be small in $H^{r+1}$. As it does not decay, the condition $r>d/2$ in \cref{thm:prescribed-stability} is necessary.

The idea of the construction is the following. We multiply two gauge transformations that oscillate near a point, in two directions of the Lie algebra that do not commute. To leading order the connection is linear in the slopes of the oscillations, whereas its transverse part comes from the commutator and is quadratic. We therefore want steep oscillations with a small norm. For $r<d/2$ one oscillation in each factor is enough, since at a fixed slope its contribution to the $H^r$ norm of the connection tends to zero with its length scale. For $r=d/2$ this contribution does not depend on the length scale, and we superpose oscillations at many scales in one of the factors. Their slopes add up at the point, while the norm of the sum grows more slowly, since different scales are almost orthogonal. The other factor is concentrated near the point, where it meets the full slope.

\begin{proposition}[Obstruction in the initial gauge]
\label{prop:transverse-obstruction}
Let $\g$ be non-Abelian and $d/2-1\le r\le d/2$. There is a sequence $h\to0$ with pure gauge connections $e^{hp_h}$ such that
\begin{equation}
 \norm{p_h}_{H_h^r}\to0,\qquad \norm{\Pi_h^\perp p_h}_{H_h^{r+1}}\ge c>0.
 \label{eq:transverse-obstruction}
\end{equation}
In particular, the estimate \eqref{eq:initial-gauge-stability} does not hold for these indices.
\end{proposition}

\begin{proof}
We first construct smooth pure gauges $A_K$ on $\T^d$, such that $A_K\to0$ in $H^r$ whereas $\dd A_K$ does not. Let $X,Y\in\g$ with $[X,Y]\ne0$. Let $\chi$ and $v$ be real smooth functions on $\R^d$, supported in the unit ball and in the ball of radius $\frac12$, respectively, such that $\chi=1$ on the latter ball and $\dd v\wedge\dd x^1\ne0$. Functions supported in the ball of radius $\frac12$ are regarded as functions on $\T^d$. With $\sigma=d/2-r\in[0,1]$ and $K=1,2,\ldots$ we set $u_K(x)=2^{-K}v(2^Kx)$, and define $f_K$ and $\kappa_K$ by
\begin{equation}
\begin{aligned}
 f_K(x)&=x_1\chi(2^Kx),&\kappa_K&=1&&\text{if }\sigma>0,\\
 f_K(x)&=\frac1{\sqrt K}\sum_{j=1}^Kx_1\chi(2^jx),&\qquad\kappa_K&=\sqrt K&\qquad&\text{if }\sigma=0.
\end{aligned}
\end{equation}
Then $\dd f_K=\kappa_K\,\dd x^1$ on the support of $u_K$. For a smooth function $F$ on $\R^d$ with support in the unit ball and $j\ge1$ we have
\begin{equation}
 \norm{F(2^j\cdot)}_{H^s}\le C2^{j(s-d/2)},\qquad s\ge0,
 \label{eq:dilation}
\end{equation}
where $C$ depends only on $s$ and on bounds for finitely many derivatives of $F$. If $F\ne0$, a similar lower bound holds for large $j$. Indeed, $F(2^j\cdot)$ has the Fourier coefficients $2^{-jd}\hat F(2^{-j}m)$, so $2^{2j(d/2-s)}\norm{F(2^j\cdot)}_{H^s}^2$ is a Riemann sum, which converges to $\int_{\R^d}\abs{2\pi\xi}^{2s}\abs{\hat F(\xi)}^2\,\dd\xi>0$. By \eqref{eq:dilation} we have $\norm{\dd u_K}_{H^r}\le C2^{-K\sigma}$, and $\norm{\dd f_K}_{H^r}\le C2^{-K\sigma}$ for $\sigma>0$. The latter holds also for $\sigma=0$, since $\dd f_K$ is then $K^{-1/2}$ times the sum of the dilates $F_j=F(2^j\cdot)$ of a fixed one-form, and for $j\le l$ and $0<\theta<r$ we have
\begin{equation}
 \abs{\ip{F_j}{F_l}_{H^r}}\le\norm{F_j}_{H^{r+\theta}}\norm{F_l}_{H^{r-\theta}}\le C2^{-\theta(l-j)}.
\end{equation}

Now let $\eps_K>0$ with $\eps_K^2\kappa_K2^{-K\sigma}=1$, and put $g_K=e^{\eps_Kf_KX}e^{\eps_Ku_KY}$ and $A_K=g_K^{-1}\dd g_K$. Then
\begin{equation}
\begin{aligned}
 A_K&=\eps_KX\,\dd f_K+\eps_KY\,\dd u_K+\eps_K\kappa_K\bigl(\Ad_{e^{-\eps_Ku_KY}}X-X\bigr)\dd x^1,\\
 \dd A_K&=\eps_K^2\kappa_K\Ad_{e^{-\eps_Ku_KY}}[X,Y]\,\dd u_K\wedge\dd x^1.
\end{aligned}
\end{equation}
The first two terms of $A_K$ are bounded in $H^r$ by $C\eps_K2^{-K\sigma}$, which is $C2^{-K\sigma/2}$ for $\sigma>0$ and $CK^{-1/4}$ for $\sigma=0$. The difference $\Ad_{e^{-\eps_Ku_KY}}-I$ is a function of $y=2^Kx$, which is $O(\eps_K2^{-K})$ together with all its derivatives in $y$, so the third term is $O(2^{-K})$ in $H^r$. For the same reason $\dd A_K$ differs from $\eps_K^2\kappa_K[X,Y]\,\dd u_K\wedge\dd x^1$ by $O(\eps_K2^{-K})$ in $H^r$, and the norm of the latter is bounded below. Therefore $\norm{A_K}_{H^r}\to0$ and $\norm{\dd A_K}_{H^r}\ge2c>0$ for large $K$.

For fixed $K$ let $p_{h,K}=h^{-1}\Log\mathcal A_h(A_K)$. As $h\to0$, the discrete $H_h^r$ norms of $p_{h,K}$ and $d_0p_{h,K}$ converge to the $H^r$ norms of $A_K$ and $\dd A_K$. Indeed, $p_{h,K}$ and $d_0p_{h,K}$ are sampled from $A_K+O_{C^\infty}(h)$ and $\dd A_K+O_{C^\infty}(h)$. Hence their Fourier coefficients converge for each frequency, and by \cref{lem:sampling} with a larger index the contribution of high frequencies is small uniformly in $h$. We choose $h=h_K$ small enough, and obtain \eqref{eq:transverse-obstruction} for $p_h=p_{h_K,K}$, since $d_0=d_0\Pi_h^\perp$ and thus $\norm{\Pi_h^\perp p_h}_{H_h^{r+1}}\ge\norm{d_0p_h}_{H_h^r}$. All the plaquettes of $e^{hp_h}$ are the identity, so the Wilson flow is stationary, and with $c_h=0$ the left-hand side of \eqref{eq:initial-gauge-stability} is at least $c\sqrt T$, whereas $\hat\kappa_h=\norm{p_h}_{H_h^r}\to0$.
\end{proof}

Geometrically, the transverse component appears because the gauge orbit is curved, while $\Pi_h^\perp$ is defined by its tangent space at the identity. The connections in the proof vary with the mesh. For the exact samples of a fixed smooth solution, \eqref{eq:main-exact} holds at every index. In the example the $H_h^r$ norm of the error itself tends to zero, so an estimate for this norm alone is not excluded.

\section{Concluding remarks}
\label{sec:conclusion}

We have assumed that the bundle is trivial. For $G=SU(\nu)$ and $d\le3$ this is no restriction, since every principal $G$-bundle over $\T^d$ is then trivial. For $G=U(1)$ with $d\ge2$, and for $G=SU(\nu)$ with $\nu\ge2$ and $d\ge4$, there are bundles with nonzero Chern classes. We expect the results to extend to nontrivial bundles, if lattice connections are compared multiplicatively, as in \cref{rem:covariant-gauge-term}, and the norms are defined by covariant differences.

The estimates proved here concern smooth solutions. For rough initial fields, such as lattice connections sampled from a gauge-field measure, they can be applied from a positive time on, if by then the lattice solution is close to the exact sample of a smooth solution. Related problems for random distributional initial data and lattice Langevin dynamics are studied in \cite{CaoChatterjee2023,ChevyrevShen2026,ChevyrevQuShen2026}.

The proof of convergence combines a consistency estimate with a stability estimate that applies to general references. The same approach can be tried for other discretizations. The Symanzik flow has a different action, and the Zeuthen flow has also a different metric on the space of lattice connections \cite{FodorEtAl2014,RamosSint2016}. Here one needs higher-order consistency of the force, and a stability estimate for the new principal part at all lattice frequencies. On simplicial meshes, positive diagonal Hodge weights give a natural class of Wilson-type actions, and the question is whether the corresponding estimates are uniform in the mesh. For the hyperbolic Yang--Mills equations, one needs an energy that controls both the connection and the electric field, and is compatible with the Gauss constraint (cf.\ \cite{ChristiansenWinther2006}).

\appendix

\section{Discrete Sobolev and product estimates}
\label[appendix]{app:discrete-calculus}

In this appendix we prove the estimates in the discrete Sobolev norms \eqref{eq:Hh-norm} that are used in the paper. \Cref{lem:sobolev-calculus} contains the embedding and product estimates. They are discrete versions of the usual ones, see, e.g., \cite{HolstMaxwellTsogtgerel2023} for the index conditions in the continuum, and \cite{MartinPerkowski2019} for related uniform estimates on lattices. \Cref{lem:wiener-calculus} concerns the limiting index $r=d/2$, and is needed only in \cref{sec:critical}. All the constants are independent of $h$, and the product estimates hold, up to a constant factor, for fixed bilinear maps between finite-dimensional coefficient spaces.

The frequencies belong to $(\mathbb Z/N\mathbb Z)^d$, and the Fourier coefficients of a product are given by the convolution $\widetilde{uv}=\tilde u*\tilde v$ on this group. We set
\begin{equation}
 \langle m\rangle_N=(1+|m|_N^2)^{1/2},
 \label{eq:frequency-weight}
\end{equation}
where $|m|_N$ is the Euclidean length of a shortest representative modulo $N$. This weight is uniformly comparable to $(1+\lambda_h(m))^{1/2}$, and satisfies $\langle k\rangle_N\le\langle l\rangle_N+\langle m\rangle_N$ for $k=l+m$.

\begin{lemma}[Embedding and product estimates]
\label{lem:sobolev-calculus}
Shifts are isometries on $H_h^k$, and for every $k\in\R$ we have
\begin{equation}
 \norm{\pa_{j,h}^\pm u}_{H_h^k}\le\norm{u}_{H_h^{k+1}},
 \qquad \ip{\Delta_hu}{u}_{H_h^k}
  =\norm{u}_{H_h^{k+1}}^2-\norm{u}_{H_h^k}^2 .
 \label{eq:flat-estimates}
\end{equation}
For $r>d/2$ and $|s|\le r$, we have
\begin{equation}
 \norm{u}_{\ell^\infty}\le C_r\norm{u}_{H_h^r},
 \qquad
 \norm{uv}_{H_h^s}\le C_r\norm{u}_{H_h^r}\norm{v}_{H_h^s}.
 \label{eq:algebra-embedding}
\end{equation}
More generally, if $s_1+s_2\ge0$, $s\le\min(s_1,s_2)$ and $s_1+s_2-s\ge d/2$, with the last inequality strict if $s_1+s_2=0$ or $s=\min(s_1,s_2)$, then we have
\begin{equation}
 \norm{uv}_{H_h^s}\le C\norm{u}_{H_h^{s_1}}\norm{v}_{H_h^{s_2}}.
 \label{eq:discrete-product}
\end{equation}
\end{lemma}

\begin{proof}
Shifts are Fourier multipliers of modulus one. The symbol of $\pa_{j,h}^+$ has squared modulus at most $\lambda_h(m)$, and the backward symbol differs only by a phase. The identity for $\Delta_h$ follows from $(1+\lambda_h)^k\lambda_h=(1+\lambda_h)^{k+1}-(1+\lambda_h)^k$. For the embedding, Fourier inversion and the Cauchy--Schwarz inequality give
\begin{equation}
 \norm{u}_{\ell^\infty}\le \sum_m|\tilde u(m)|
 \le\bigl(\sum_m(1+\lambda_h(m))^{-r}\bigr)^{1/2}
     \norm{u}_{H_h^r}.
 \label{eq:fourier-embedding}
\end{equation}
The last sum is uniformly bounded for $r>d/2$, since $\lambda_h(m)$ is uniformly comparable to $|m|_N^2$.

The product estimate in \eqref{eq:algebra-embedding} is the special case $s_1=r$, $s_2=s$ of \eqref{eq:discrete-product}. By duality, with $s_3=-s$, it suffices for \eqref{eq:discrete-product} to prove
\begin{equation}
 \sum_{k_1+k_2+k_3=0} f_1(k_1)f_2(k_2)f_3(k_3)
 \le C\prod_{i=1}^3
      \norm{\langle\cdot\rangle_N^{s_i}f_i}_{\ell^2}
 \label{eq:trilinear}
\end{equation}
for nonnegative sequences $f_i$. The hypotheses on the indices become $s_i+s_j\ge0$ for $i\ne j$ and $\sum_i s_i\ge d/2$, with $s_i+s_j>0$ for every $i\ne j$ if $\sum_i s_i=d/2$.

Let $S_j=\{k:2^j\le\langle k\rangle_N<2^{j+1}\}$ for $j\ge0$, let $f_{i,j}$ be the restriction of $f_i$ to $S_j$, and put $A_i(j)=\norm{\langle\cdot\rangle_N^{s_i}f_{i,j}}_{\ell^2}$. Then the $\ell^2$ norm of $A_i$ is the norm of $f_i$ on the right-hand side of \eqref{eq:trilinear}. There are at most $C_d2^{jd}$ frequencies in $S_j$. If $k_1+k_2+k_3=0$, then the two largest shell indices differ by at most one, by the triangle inequality for $\langle\cdot\rangle_N$.

Consider the region where the first frequency is in a lowest shell $S_\ell$, and let $j=\min(j_2,j_3)$ be the smaller of the other two shell indices. Thus $\ell\le j$ and $j_2,j_3\in\{j,j+1\}$. For fixed shell indices, Young's inequality for convolutions bounds the sum in \eqref{eq:trilinear} by
\begin{equation}
 \norm{f_{1,\ell}}_{\ell^1}\norm{f_{2,j_2}}_{\ell^2}\norm{f_{3,j_3}}_{\ell^2}
 \le CK_{j\ell}A_1(\ell)A_2(j_2)A_3(j_3),\qquad
 K_{j\ell}=2^{\ell(d/2-s_1)-j(s_2+s_3)},
 \label{eq:shell-bound}
\end{equation}
since $\norm{f_{1,\ell}}_{\ell^1}\le C2^{\ell d/2}\norm{f_{1,\ell}}_{\ell^2}$. The index conditions imply
\begin{equation}
 \sup_{j\ge0}\sum_{\ell=0}^j K_{j\ell}^2<\infty.
 \label{eq:shell-sum}
\end{equation}
Indeed, if $s_1<d/2$, the geometric sum is bounded by $C2^{2j(d/2-\sum_i s_i)}\le C$. If $s_1>d/2$, the sum over $\ell$ is bounded and $s_2+s_3\ge0$. If $s_1=d/2$, we have $s_2+s_3>0$, so $(j+1)2^{-2j(s_2+s_3)}$ is bounded. We sum \eqref{eq:shell-bound} over $\ell$ and then over $j$, for each of the three possible pairs $(j_2,j_3)$. Using the Cauchy--Schwarz inequality in both sums, we obtain the bound $C\norm{A_1}_{\ell^2}\norm{A_2}_{\ell^2}\norm{A_3}_{\ell^2}$. The regions where the second or third frequency is in a lowest shell are treated by permuting the indices.
\end{proof}

At $r=d/2$ the space $H_h^r$ fails to be an algebra uniformly in $h$. In \cref{sec:critical} we replace it by its intersection with the discrete Wiener algebra $\mathsf W_h$. For $r\ge0$ we set $X_h^r=\mathsf W_h\cap H_h^r$, with the norms
\begin{equation}
 \norm{u}_{\mathsf W_h}=\sum_m|\tilde u(m)|,
 \qquad
 \norm{u}_{X_h^r}=\norm{u}_{\mathsf W_h}+\norm{u}_{H_h^r}.
 \label{eq:wiener-space}
\end{equation}

\begin{lemma}[Wiener and multiplier estimates]
\label{lem:wiener-calculus}
The Wiener norm satisfies
\begin{equation}
 \norm{u}_{\ell^\infty}\le\norm{u}_{\mathsf W_h},
 \qquad
 \norm{uw}_{\mathsf W_h}
 \le\norm{u}_{\mathsf W_h}\norm{w}_{\mathsf W_h}.
\end{equation}
For $r\ge0$ we have
\begin{equation}
 \norm{uw}_{H_h^r}
 \le C_r\bigl(\norm{u}_{H_h^r}\norm{w}_{\mathsf W_h}
             +\norm{u}_{\mathsf W_h}\norm{w}_{H_h^r}\bigr),
 \label{eq:wiener-algebra}
\end{equation}
so $X_h^r$ is an algebra uniformly in $h$. For $r=d/2$ and $|s|<r$, we have
\begin{equation}
 \norm{uw}_{H_h^s}
 \le C_s\norm{u}_{X_h^r}\norm{w}_{H_h^s}.
 \label{eq:wiener-multiplier}
\end{equation}
For $r\ge d/2$ and $s\le r$, with $s<r$ if $r=d/2$, we also have the inverse estimate
\begin{equation}
 \norm{u}_{X_h^r}\le C_{r,s}h^{s-r}\norm{u}_{H_h^s}.
 \label{eq:scaled-wiener}
\end{equation}
\end{lemma}

\begin{proof}
Fourier inversion gives the maximum norm bound, and the algebra estimate in $\mathsf W_h$ holds because $\ell^1$ is an algebra under convolution. For $r\ge0$ and $k=l+m$ we have $\langle k\rangle_N^r\le C_r(\langle l\rangle_N^r+\langle m\rangle_N^r)$. Inserting this into the convolution formula and using Young's inequality from $\ell^2\times\ell^1$ to $\ell^2$, we obtain \eqref{eq:wiener-algebra}.

For \eqref{eq:wiener-multiplier}, we follow the proof of \eqref{eq:trilinear} with the indices $(d/2,s,-s)$ and $f_1=|\tilde u|$. In the region where the first frequency is in a lowest shell, we keep the $\ell^1$ norm in \eqref{eq:shell-bound}. The weights on the other two shells are comparable and their exponents sum to zero, so the left-hand side is at most $C\norm{f_{1,\ell}}_{\ell^1}A_2(j_2)A_3(j_3)$. Since $\sum_\ell\norm{f_{1,\ell}}_{\ell^1}=\norm{u}_{\mathsf W_h}$, this region contributes at most $C\norm{u}_{\mathsf W_h}\norm{A_2}_{\ell^2}\norm{A_3}_{\ell^2}$. In the other two regions, the exponent of the lowest shell is $s$ or $-s$, which is less than $d/2$. The three exponents sum to $d/2$, so \eqref{eq:shell-sum} holds, and these regions contribute at most $C\norm{u}_{H_h^r}\norm{A_2}_{\ell^2}\norm{A_3}_{\ell^2}$. Now \eqref{eq:wiener-multiplier} follows by duality.

For the inverse estimate, $1+\lambda_h\le C_dh^{-2}$ gives $\norm{u}_{H_h^r}\le C_{r,s}h^{s-r}\norm{u}_{H_h^s}$ for $s\le r$. If $r>d/2$, then $\norm{u}_{\mathsf W_h}\le C_r\norm{u}_{H_h^r}$ by \eqref{eq:fourier-embedding}. For $r=d/2$ and $s<r$, the Cauchy--Schwarz inequality gives
\begin{equation}
 \norm{u}_{\mathsf W_h}\le
 C\bigl(\sum_m\langle m\rangle_N^{-2s}\bigr)^{1/2}
 \norm{u}_{H_h^s}
 \le C_s h^{s-d/2}\norm{u}_{H_h^s},
\end{equation}
where the last inequality follows by counting shells up to $\langle m\rangle_N\le C_dN$. This proves \eqref{eq:scaled-wiener}.
\end{proof}

\section*{Acknowledgements}

This work was partially supported by the Natural Sciences and Engineering Research Council of Canada (NSERC) through Discovery Grant RGPIN-2020-04389.

\section*{Use of AI tools}

The initial draft of this paper was written by the author, and contained the proof of convergence based on the DeTurck trick. The later parts, including the results in the initial gauge, the asymptotic expansion and extrapolation, and the stability at low Sobolev indices, were developed by the author with the help of AI assistants. AI assistants were also used in drafting and revising the text, in literature searches, and in writing the numerical code. Throughout this process, the author set the direction and contributed ideas at every stage, and questioned and reworked the paper in many rounds, from the overall structure and the choice of results to the details of the proofs and the wording of individual sentences. The author has checked all the proofs, the numerical results and the references, and takes full responsibility for the contents of this paper.


\begin{thebibliography}{99}
\setlength{\itemsep}{2pt plus 1pt}

\bibitem{AronowLopatto2026}
P.~M.~Aronow and P.~Lopatto,
\emph{The continuum limit of three-dimensional SU(2) lattice Yang--Mills theory on a torus IV: Wilson flow and continuum measure},
Hexagon preprint 2610.00511 (2026).

\bibitem{BlanesCasasRos2000}
S.~Blanes, F.~Casas, and J.~Ros,
\emph{Improved high order integrators based on the Magnus expansion},
BIT \textbf{40} (2000), 434--450.

\bibitem{CaoChatterjee2023}
S.~Cao and S.~Chatterjee,
\emph{The Yang--Mills heat flow with random distributional initial data},
Commun. Partial Differential Equations \textbf{48} (2023), no.~2, 209--251.

\bibitem{ChevyrevShen2026}
I.~Chevyrev and H.~Shen,
\emph{Invariant measure and universality of the 2D Yang--Mills Langevin dynamic},
Comm. Pure Appl. Math. \textbf{79} (2026), no.~8, 1973--2102.

\bibitem{ChevyrevQuShen2026}
I.~Chevyrev, Y.~Qu, and H.~Shen,
\emph{Scaling limit of the 3D abelian Yang--Mills Langevin dynamics},
arXiv:2608.27828 (2026).

\bibitem{ChristiansenHalvorsen2009}
S.~H.~Christiansen and T.~G.~Halvorsen,
\emph{Convergence of lattice gauge theory for Maxwell's equations},
BIT Numer. Math. \textbf{49} (2009), no.~4, 645--667.

\bibitem{ChristiansenHalvorsen2011}
S.~H.~Christiansen and T.~G.~Halvorsen,
\emph{Discretizing the Maxwell--Klein--Gordon equation by the lattice gauge theory formalism},
IMA J. Numer. Anal. \textbf{31} (2011), no.~1, 1--24.

\bibitem{ChristiansenWinther2006}
S.~H.~Christiansen and R.~Winther,
\emph{On constraint preservation in numerical simulations of Yang--Mills equations},
SIAM J. Sci. Comput. \textbf{28} (2006), no.~1, 75--101.

\bibitem{DeTurck1983}
D.~M.~DeTurck,
\emph{Deforming metrics in the direction of their Ricci tensors},
J. Differential Geom. \textbf{18} (1983), 157--162.

\bibitem{DimakisMullerHoissen1994}
A.~Dimakis and F.~M\"uller-Hoissen,
\emph{Discrete differential calculus, graphs, topologies and gauge theory},
J. Math. Phys. \textbf{35} (1994), 6703--6735.


\bibitem{Donaldson1985}
S.~K.~Donaldson,
\emph{Anti self-dual Yang--Mills connections over complex algebraic surfaces and stable vector bundles},
Proc. London Math. Soc. (3) \textbf{50} (1985), 1--26.

\bibitem{Du1998}
Q.~Du,
\emph{Discrete gauge invariant approximations of a time dependent Ginzburg--Landau model of superconductivity},
Math. Comp. \textbf{67} (1998), no.~223, 965--986.

\bibitem{FodorEtAl2014}
Z.~Fodor, K.~Holland, J.~Kuti, S.~Mondal, D.~Nogradi, and C.~H.~Wong,
\emph{The lattice gradient flow at tree-level and its improvement},
J. High Energy Phys. 2014, no.~9, 018.

\bibitem{Gross2017}
L.~Gross,
\emph{Stability of the Yang--Mills heat equation for finite action},
arXiv:1711.00114 (2017).

\bibitem{Gross2022}
L.~Gross,
\emph{The Yang--Mills heat equation with finite action in three dimensions},
Mem. Amer. Math. Soc. \textbf{275} (2022), no.~1349.
We consulted the preprint version, arXiv:1606.04151v2 (2017).

\bibitem{Grotowski2001}
J.~F.~Grotowski,
\emph{Finite-time blow-up for the Yang--Mills heat flow in higher dimensions},
Math. Z. \textbf{237} (2001), 321--333.

\bibitem{HairerLubich1984}
E.~Hairer and C.~Lubich,
\emph{Asymptotic expansions of the global error of fixed-stepsize methods},
Numer. Math. \textbf{45} (1984), 345--360.

\bibitem{HolstMaxwellTsogtgerel2023}
M.~Holst, D.~Maxwell, and G.~Tsogtgerel,
\emph{A scaling approach to elliptic theory for geometrically-natural differential operators with Sobolev-type coefficients},
arXiv:2306.15842 (2023).

\bibitem{JahnMooreRobaina2019}
P.~T.~Jahn, G.~D.~Moore, and D.~Robaina,
\emph{Estimating $\chi_{\rm top}$ lattice artifacts from flowed SU(2) calorons},
Eur. Phys. J. C \textbf{79} (2019), 510.

\bibitem{KamataSasaki2017}
N.~Kamata and S.~Sasaki,
\emph{Numerical study of tree-level improved lattice gradient flows in pure Yang--Mills theory},
Phys. Rev. D \textbf{95} (2017), 054501.

\bibitem{Luscher2010maps}
M.~L\"uscher,
\emph{Trivializing maps, the Wilson flow and the HMC algorithm},
Comm. Math. Phys. \textbf{293} (2010), 899--919.

\bibitem{Luscher2010}
M.~L\"uscher,
\emph{Properties and uses of the Wilson flow in lattice QCD},
J. High Energy Phys. 2010, no.~8, 071; erratum, J. High Energy Phys. 2014, no.~3, 092.

\bibitem{LuscherWeisz2011}
M.~L\"uscher and P.~Weisz,
\emph{Perturbative analysis of the gradient flow in non-abelian gauge theories},
J. High Energy Phys. 2011, no.~2, 051.

\bibitem{MartinPerkowski2019}
J.~Martin and N.~Perkowski,
\emph{Paracontrolled distributions on Bravais lattices and weak universality of the 2d parabolic Anderson model},
Ann. Inst. Henri Poincar\'e Probab. Stat. \textbf{55} (2019), 2058--2110.

\bibitem{Naito1994}
H.~Naito,
\emph{Finite time blowing-up for the Yang--Mills gradient flow in higher dimensions},
Hokkaido Math. J. \textbf{23} (1994), no.~3, 451--464.

\bibitem{Rade1992}
J.~R\aa de,
\emph{On the Yang--Mills heat equation in two and three dimensions},
J. Reine Angew. Math. \textbf{431} (1992), 123--163.

\bibitem{RamosSint2016}
A.~Ramos and S.~Sint,
\emph{Symanzik improvement of the gradient flow in lattice gauge theories},
Eur. Phys. J. C \textbf{76} (2016), 15.

\bibitem{Shen2021}
H.~Shen,
\emph{Stochastic quantization of an Abelian gauge theory},
Comm. Math. Phys. \textbf{384} (2021), 1445--1512.

\bibitem{Stetter1965}
H.~J.~Stetter,
\emph{Asymptotic expansions for the error of discretization algorithms for non-linear functional equations},
Numer. Math. \textbf{7} (1965), 18--31.

\bibitem{Waldron2019}
A.~Waldron,
\emph{Long-time existence for Yang--Mills flow},
Invent. Math. \textbf{217} (2019), 1069--1147.

\end{thebibliography}
\end{document}